\documentclass[lineno]{biometrika}

\usepackage{amsmath}
\usepackage{newtxtext}
\usepackage[subscriptcorrection]{newtxmath}

\usepackage{booktabs}
\usepackage{graphicx}

\usepackage{hyperref}
\hypersetup{
    colorlinks=true,
    linkcolor=blue,
    citecolor=blue,
    urlcolor=blue
}

\ifdefined\conjecture
\else
    \newtheorem{conjecture}{Conjecture}
\fi

\renewcommand{\Pr}{\mathop{\mathrm{pr}}\nolimits}

\begin{document}

\nolinenumbers


\markboth{C. E. Rodr\'iguez}
{Nonasymptotic confidence intervals}

\title{Nonasymptotic confidence intervals
for finite population means using spacings}

\author{Carlos E. Rodr\'iguez}

\affil{Department of Probability and Statistics,\\
Instituto de Investigaciones en Matem\'aticas
Aplicadas y en Sistemas,\\
Universidad Nacional Aut\'onoma de M\'exico,\\
Avenida Universidad 3000, Circuito Escolar s/n,
04510 Mexico City, Mexico
\email{carloserwin@sigma.iimas.unam.mx}}

\maketitle

\thispagestyle{headings}

\begin{abstract}
We develop a spacing-based approach to nonasymptotic
inference for finite-population means under simple
random sampling without replacement.
A stochastic coupling transfers the validity of
Gaffke's mean-testing statistic under independent
sampling to arbitrary nonnegative finite populations
through a deterministic threshold correction.
A second coupling provides a corresponding correction
for the discrete-spacing statistic.
Inverting the corrected tests yields two-sided
confidence intervals for populations supported on
a known bounded interval, with the continuous-spacing
interval contained in its discrete counterpart
when exact auxiliary quantiles are used.
We further show that the coverage guarantee can
be preserved by replacing exact auxiliary quantiles
with suitably chosen Monte Carlo order statistics.
An exact characterization of the additional interval
length introduced by the continuous correction
explains its dependence on the sampling fraction.
In all 175 numerical scenarios, the proposed
continuous-spacing interval and all six general
nonasymptotic competitors achieved empirical
coverage above the nominal level.
In the 84 scenarios with sample sizes of at
most 100 and sampling fractions of at most one
per cent, the proposed interval had a smaller
estimated expected length than every general
competitor, with an average reduction of approximately
29 per cent relative to the shortest competitor
in each scenario.
\end{abstract}

\section{Introduction}
\label{sec:introduction}

Inference for finite-population means is a fundamental
problem in survey sampling \citep{neyman},
with applications ranging from official statistics and
public opinion surveys to auditing and quality control.
Let $y_{1:N}=(y_1,\ldots,y_N)$ denote a fixed finite
population of size $N$, with mean
$\mu_N=N^{-1}\sum_{i=1}^N y_i$, and let $Y_{1:n}$
denote a simple random sample without replacement
(SRSWOR), recorded in its order of extraction.
Write $f=n/N$ for the sampling fraction and
$\Pr_d$ for probability with respect to the sampling
design. In this setting, uncertainty arises exclusively
from the selection of the sampled units, rather than
from an assumed stochastic mechanism generating the
population values.

Classical design-based inference for $\mu_N$
typically relies on the sample mean and an estimate
of its sampling variance
\citep{cochran,tille2020sampling,lohr2021sampling},
together with a normal approximation justified by
finite-population central limit theorems
\citep{Hajek1960,normality,LiDing2017}.
Although effective in many applications, this
approach need not provide reliable coverage
for small samples or populations containing
rare extreme values
\citep{RosenblumVanDerLaan2009}.
Indeed, if the variable of interest takes the value
one for a single population unit and zero for the
remaining $N-1$ units, the usual normal confidence
interval based on the sample variance collapses to
$\{0\}$ whenever the nonzero unit is not sampled.
For $n\geq2$, its coverage probability therefore
cannot exceed $n/N$, and hence tends to zero
along sequences for which $n/N\to0$,
even if $n\to\infty$.

This example illustrates the distinction between
asymptotic validity under regularity conditions
and uniform finite-sample validity over a class
of populations.
Achieving the latter requires methods that remain
valid under the dependence induced by the
sampling design.
The challenge is not merely to guarantee coverage,
but to obtain intervals that are sufficiently
informative in practice.

For bounded finite populations, a classical approach
to nonasymptotic inference relies on concentration
inequalities.
\citet{Hoeffding1963} established probability bounds
for sums of bounded random variables that also
apply to sampling without replacement, and
\citet{Serfling1974} sharpened these bounds by
accounting for the sampling fraction.
\citet{BardenetMaillard2015} subsequently obtained
improved Hoeffding--Serfling inequalities and
developed Bernstein--Serfling inequalities based
on the population variance, together with empirical
Bernstein--Serfling inequalities that use the
sample variance.
A complementary approach exploits the sequential
structure of sampling without replacement.
\citet{WaudbySmithRamdas2020} constructed
Hoeffding and empirical Bernstein confidence
sequences using predictable supermartingales,
while \citet{WaudbySmithRamdas2024}
developed betting-based confidence sequences
that adapt to unknown population variability.
Both approaches yield nonasymptotic confidence
intervals at fixed sample sizes.

A rather different approach was introduced by
\citet{Gaffke2005} in the context of independent
sampling; see \citet{Michael2025} for a detailed
account of the construction and its conjectured
finite-sample validity. For a nonnegative vector $x_{1:n}$,
consider the statistic
\[
K(x_{1:n})
=
\Pr_*\left(\sum_{i=1}^n D_i x_i\leq 1\right),
\]
where $D_{0:n}\sim\operatorname{Dirichlet}(1,\ldots,1)$
and $\Pr_*$ denotes probability with respect to
this auxiliary distribution.
Unlike confidence procedures based on a small
collection of sample summaries, this construction
incorporates the entire observed sample configuration
through the distribution of a randomly weighted mean.
Related confidence bounds for bounded means under
independent sampling were investigated by
\citet{LearnedMillerThomas2020} and
\citet{PhanThomasLearnedMiller2021}.

Following partial results by \citet{Michael2025},
\citet{VlassisThomas2026} established the validity
of Gaffke's statistic: if $X_1,\ldots,X_n$ are
independent nonnegative random variables with
$\mathbb E(X_i)\leq 1$ for every $i$, then
\[
\Pr\{K(X_{1:n})\leq\alpha\}\leq\alpha,
\qquad 0\leq\alpha\leq1.
\]
Importantly, the variables need not be identically
distributed.
For observations sharing a common mean, inversion
of this statistic yields nonasymptotic lower
confidence bounds and, when the observations
are bounded, two-sided confidence intervals
by combining bounds in opposite directions.
\citet{MingEtAl2026} recently investigated their
statistical properties under independent and
identically distributed sampling, establishing
first-order asymptotic efficiency of the equal-tailed
interval for distributions with positive variance
in Gaussian, moderate-deviation and large-deviation
regimes, despite the inadmissibility
of Gaffke's statistic.
Complementary computational developments for
observations with known finite support were
considered by \citet{Abraham2026}.

Although the validity result of
\citet{VlassisThomas2026} applies directly to
sampling with replacement from a finite population,
it does not automatically extend to sampling
without replacement.
A natural question is whether the inferential
advantages of Gaffke's construction can be retained
when uncertainty is governed by the sampling design.

To address this question, we exploit the connection
between continuous Dirichlet spacings and the
discrete spacings induced by SRSWOR.
When the population units are arranged in
nondecreasing order of their values, with ties
broken deterministically, the sampled ranks
determine the numbers of unobserved units between
consecutive sampled units, as well as those
preceding the first and following the last
sampled unit.
These discrete spacings have a Dirichlet--multinomial
distribution depending only on $N$ and $n$,
suggesting a natural finite-population counterpart
of Gaffke's statistic.
However, the actual spacings are generally dependent
on the observed sample values.
We establish by explicit counterexamples that
neither the original continuous statistic nor
its discrete-spacing counterpart is generally
a valid $p$-value under SRSWOR.

For nonnegative finite populations, our main
contribution is to overcome this difficulty by
coupling a sample drawn without replacement with
a collection of independent nonnegative random
variables.
These variables dominate a deterministically
rescaled version of the sample coordinatewise,
while having expectations no greater than $\mu_N$.
This construction allows us to transfer the validity
of Gaffke's statistic to the without-replacement
setting. Specifically, writing
$c_{N,n}=(N-n+1)/N$, we establish that
\[
p_C(Y;\mu_0)=K(c_{N,n}Y_{1:n}/\mu_0)
\]
is a valid design-based $p$-value for testing
$H_0:\mu_N\leq\mu_0$ against $H_1:\mu_N>\mu_0$,
for any $\mu_0>0$.
Thus, validity is restored by modifying the
hypothesized mean rather than the nominal
significance level.
A related coupling of the continuous and discrete
auxiliary weighted means yields a corresponding
correction for the discrete statistic.

Inverting the corrected tests
\citep[Theorem~9.2.2]{CasellaBerger2002}
gives nonasymptotic lower confidence bounds for
arbitrary nonnegative finite populations and
two-sided confidence intervals for populations
supported on a known bounded interval.
Neither construction requires knowledge of the
population variance.
Moreover, under the proposed corrections, the
continuous-spacing interval constructed from exact
auxiliary quantiles is contained in its discrete
counterpart for every sample configuration,
providing a theoretical justification for
favouring the continuous construction.
We also establish that suitable Monte Carlo
order statistics may replace the exact auxiliary
quantiles without sacrificing the finite-sample
coverage guarantee, which then holds jointly
over the sampling design and the auxiliary
simulation scheme.

The practical advantages and limitations of the
proposed methodology are investigated through
175 numerical scenarios involving different
population configurations, sample sizes and
sampling fractions.
We compare the continuous-spacing interval with
six general nonasymptotic competitors, including
concentration-based procedures, an oracle interval
using the population variance, and the hedged
betting interval of \citet{WaudbySmithRamdas2024}.
Across all 84 scenarios with $n\leq100$ and
$f\leq0.01$, the proposed interval achieves a
smaller estimated expected length than every
general competitor, with an average reduction
of approximately $29\%$ relative to the smallest
competing estimated expected length in each
scenario.
Its empirical coverage exceeds the nominal level
in all 175 scenarios.
This advantage does not extend uniformly to larger
sampling fractions, however. Our theoretical
analysis shows that the additional interval
length introduced by the correction can be
comparable to the sampling fraction, explaining
the deterioration in relative performance as
this fraction increases.

The Supplementary Material provides a unified
presentation of the competing procedures,
including a refined two-sided empirical
Bernstein--Serfling interval that improves upon
the direct two-sided construction while preserving
its coverage guarantee.
The accompanying GitHub repository contains documented
\texttt{R} implementations of the proposed and
competing confidence intervals, together with
usage examples, numerical checks, simulation
results and scripts for reproducing the numerical
tables in the paper (see the
\hyperref[sec:data_availability]{Data availability}
statement).

\section{Setting and notation}
\label{sec:setting}

\subsection{Inferential framework and sampling design}
\label{sec:sampling_design}

Throughout, we assume that $1\leq n\leq N$ and
write $\overline Y_n=n^{-1}\sum_{i=1}^n Y_i$
for the sample mean and $E_d$ for expectation
with respect to the sampling design.
Our objective is to construct confidence intervals
$I_{N,n,\alpha}(Y_{1:n})$ satisfying
$\Pr_d\{\mu_N\in I_{N,n,\alpha}(Y_{1:n})\}
\geq1-\alpha$ for every population in a specified
class and every $0<\alpha<1$.

For hypothesis testing and the construction of
lower confidence bounds, we consider the class
of nonnegative finite populations
$\mathcal P_N^+=[0,\infty)^N$.
For two-sided confidence intervals, we assume
that the population values belong to a known
bounded interval $[a,b]$, with $a<b$.
The affine transformation
$\widetilde y_i=(y_i-a)/(b-a)$ reduces inference
to the unit interval, since
$\mu_N=a+(b-a)\widetilde\mu_N$, where
$\widetilde\mu_N$ is the mean of the transformed
population.
Thus, without loss of generality, we consider
$\mathcal P_N^{[0,1]}=[0,1]^N$ for two-sided
inference.

Let $Z_i$ denote the inclusion indicator of
population unit $i$, taking the value one if
the unit is sampled and zero otherwise.
Under SRSWOR, $Z_{1:N}$ is uniformly distributed
over the set
\[
\mathcal Z_{N,n}
=
\left\{
z_{1:N}\in\{0,1\}^N:
\sum_{i=1}^N z_i=n
\right\}.
\]
Each vector in $\mathcal Z_{N,n}$ has probability
$n!(N-n)!/N!$, and the sample mean can be written
as $\overline Y_n=n^{-1}\sum_{i=1}^N Z_i y_i$.
The distribution of $Z_{1:N}$ is invariant under
permutations of its coordinates, so any fixed
reordering of the population preserves the
probability structure of the sampling design.

For the sequential representation of the sample,
let $\mathcal F_t=\sigma(Y_1,\ldots,Y_t)$,
with $\mathcal F_0$ the trivial sigma-field,
and write $S_t=\sum_{i=1}^t Y_i$, with $S_0=0$.
Since each draw is uniform over the remaining
population units,
\begin{equation}
E_d(Y_t\mid\mathcal F_{t-1})
=
\frac{N\mu_N-S_{t-1}}{N-t+1}
\quad (t=1,\ldots,n).
\label{eq:conditional_mean_wor}
\end{equation}
This identity characterizes the conditional means
of the dependent observations and will also be
useful in describing the competing sequential
confidence procedures.

\subsection{Population ordering and sampled ranks}
\label{sec:population_ranks}

Let $y_{(1)}\leq\cdots\leq y_{(N)}$ denote the
ordered population values, with ties resolved
according to an arbitrary but fixed ordering
of the population units.
The ordered sample values
$Y_{(1)}\leq\cdots\leq Y_{(n)}$ can then be
represented as $Y_{(i)}=y_{(R_i)}$
$(i=1,\ldots,n)$, where
$1\leq R_1<\cdots<R_n\leq N$ are the ranks of
the sampled units in the ordered population.

By the permutation invariance of the sampling
design, the rank vector $R_{1:n}$ is uniformly
distributed over
\[
\mathcal R_{N,n}
=
\{r_{1:n}\in\mathbb Z^n:
1\leq r_1<\cdots<r_n\leq N\}.
\]
In particular,
\begin{equation}
\Pr_d(R_{1:n}=r_{1:n})
=
\binom{N}{n}^{-1}
\quad (r_{1:n}\in\mathcal R_{N,n}).
\label{eq:rank_distribution}
\end{equation}
Although the ranks are generally unknown, their
joint distribution depends exclusively on $N$
and $n$. This distinction between the observed
sample values and the unobserved sampling
configuration provides the basis for the
spacing-based constructions developed in the
following section.

\section{Continuous and discrete spacing statistics}
\label{sec:spacing_statistics}

\subsection{Discrete and continuous spacings}
\label{sec:spacing_distributions}

The sampled ranks $R_{1:n}$ introduced in
Section~\ref{sec:population_ranks} determine the
discrete spacings
\[
G_i=
\begin{cases}
R_1-1, & i=0,\\
R_{i+1}-R_i-1, & i=1,\ldots,n-1,\\
N-R_n, & i=n.
\end{cases}
\]
These quantities count the unobserved population
units preceding the first sampled unit, separating
consecutive sampled units and following the last
sampled unit. The vector $G_{0:n}$ belongs to
the spacing space
\[
\mathcal G_{N,n}
=
\left\{
g_{0:n}\in\mathbb Z_{\geq0}^{n+1}:
\sum_{i=0}^n g_i=N-n
\right\}.
\]
The correspondence between $\mathcal R_{N,n}$ and
$\mathcal G_{N,n}$ is bijective, with inverse
$R_i=i+\sum_{j=0}^{i-1}G_j$ $(i=1,\ldots,n)$.
Consequently, by \eqref{eq:rank_distribution},
$G_{0:n}$ is uniformly distributed over
$\mathcal G_{N,n}$, with each configuration having
probability $n!(N-n)!/N!$.
In particular, the discrete spacings are exchangeable.

For illustration, consider an ordered population
$y_{1:8}=(0.1,0.2,\ldots,0.8)$ and suppose
that units 7, 2 and 3 are sampled in that order.
Then $Y_{1:3}=(0.7,0.2,0.3)$, whereas the
ordered sample is $(0.2,0.3,0.7)$.
The three equivalent representations of the
sampling configuration are
\[
\begin{aligned}
Z_{1:8}&=(0,1,1,0,0,0,1,0),\\
R_{1:3}&=(2,3,7),\\
G_{0:3}&=(1,0,3,1).
\end{aligned}
\]
The spacings account for all five unobserved
population units. This sampling configuration,
irrespective of the order of extraction, has
design probability $1/56$.

\begin{proposition}[Dirichlet--multinomial representation]
\label{prop:dirichlet_multinomial}
Under SRSWOR, the spacing vector satisfies
$G_{0:n}\sim\operatorname{DirMult}(N-n;1,\ldots,1)$.
Equivalently, its distribution admits the
hierarchical representation
\[
D_{0:n}\sim\operatorname{Dirichlet}(1,\ldots,1),
\qquad
G_{0:n}\mid D_{0:n}
\sim\operatorname{Multinomial}(N-n;D_{0:n}).
\]
\end{proposition}

\begin{proof}
For any $g_{0:n}\in\mathcal G_{N,n}$, the
Dirichlet--multinomial probability mass function
reduces to
\[
\frac{(N-n)!}{\prod_{i=0}^n g_i!}
\frac{\Gamma(n+1)}{\Gamma(N+1)}
\prod_{i=0}^n\Gamma(g_i+1)
=
\frac{(N-n)!\,n!}{N!}
=
\binom{N}{n}^{-1},
\]
which coincides with the uniform probability
mass function on $\mathcal G_{N,n}$.
\end{proof}

A Dirichlet vector with unit parameters
can be generated as $D_i=E_i/\sum_{j=0}^n E_j$
$(i=0,\ldots,n)$, where $E_0,\ldots,E_n$ are
independent standard exponential random variables.
Alternatively, let $U_{(1)},\ldots,U_{(n)}$ be the
order statistics of $n$ independent standard
uniform random variables and set $U_{(0)}=0$ and
$U_{(n+1)}=1$. Then
\[
D_{0:n}\overset{d}{=}
\bigl(U_{(i+1)}-U_{(i)}\bigr)_{i=0}^n.
\]
The Dirichlet--multinomial representation thus
connects the discrete spacings induced by the
sampling design with the continuous spacings
associated with independent uniform random
variables.

\subsection{Spacing-based statistics}
\label{sec:spacing_based_statistics}

Consider a nonnegative finite population.
By the ordering of its values, every unobserved
unit between two consecutive sampled units has
a value no smaller than that of the preceding
sampled unit. The same property holds for units
following the last sampled unit, while those
preceding the first sampled unit are nonnegative.
Consequently,
\[
\frac1N\sum_{i=1}^n(1+G_i)Y_{(i)}
\leq\mu_N.
\]
Although this inequality holds for every sampling
configuration, it does not directly yield a
computable bound, since the actual spacings
$G_{0:n}$ are generally unobserved and
statistically dependent on the observed sample.

To obtain a statistic depending only on the
observed values, introduce an auxiliary spacing
vector $G_{0:n}^*\sim\operatorname{Unif}
(\mathcal G_{N,n})$, independent of $Y_{1:n}$.
Equivalently, $G_{0:n}^*$ can be constructed from
an independent copy $R_{1:n}^*$ of the sampled
rank vector.
Similarly, consider an auxiliary Dirichlet vector
$D_{0:n}\sim\operatorname{Dirichlet}(1,\ldots,1)$,
independent of the observed sample.
Hereafter, $\Pr_*$ and $E_*$ denote probability
and expectation with respect to the auxiliary
variables, with the sample held fixed.

For a fixed nonnegative vector $x_{1:n}$ with
ordered entries $x_{(1)}\leq\cdots\leq x_{(n)}$,
define the auxiliary weighted means
\[
T_C(x)=\sum_{i=1}^n D_i x_{(i)},
\qquad
T_D(x)=\frac1N\sum_{i=1}^n(1+G_i^*)x_{(i)}.
\]
Both are randomly weighted averages of the
augmented sample $(0,x_{(1)},\ldots,x_{(n)})$,
with weight $D_0$ assigned to zero in the
continuous case and $G_0^*/N$ in the discrete
case.

Returning to the example in
Section~\ref{sec:spacing_distributions}, the
weighted mean based on the actual spacings
equals $0.35$, which is below the population
mean $\mu_N=0.45$.
However, the auxiliary spacing vector may take
the value $G_{0:3}^*=(0,0,0,5)$, yielding
$T_D(Y)=0.5875>\mu_N$.
Thus, although the actual and auxiliary spacing
vectors have the same marginal distribution,
replacing the former by an independent copy
need not preserve the deterministic lower-bound
property.

The corresponding statistics are
\[
K(x_{1:n})=\Pr_*\{T_C(x)\leq1\},
\qquad
K_{N,n}(x_{1:n})=\Pr_*\{T_D(x)\leq1\}.
\]
By exchangeability of the auxiliary weights,
the distributions of $T_C(x)$ and $T_D(x)$
are unchanged if the ordered arguments are
replaced by the original arguments $x_1,\ldots,x_n$.
In particular, the exponential representation
of the Dirichlet distribution gives
\[
K(x_{1:n})
=
\Pr_*\left\{
\sum_{i=1}^n(x_i-1)E_i\leq E_0
\right\},
\]
which recovers the statistic introduced by
\citet{Gaffke2005}.
The statistic $K_{N,n}$ is its discrete counterpart,
constructed from the exact spacing distribution
induced by SRSWOR.

Both statistics are symmetric and coordinatewise
nonincreasing in their arguments.
Furthermore, homogeneity of the auxiliary weighted
means implies that, for any $\mu_0>0$,
\begin{equation}
\begin{aligned}
K(x_{1:n}/\mu_0)
&=\Pr_*\{T_C(x)\leq\mu_0\},\\
K_{N,n}(x_{1:n}/\mu_0)
&=\Pr_*\{T_D(x)\leq\mu_0\}.
\end{aligned}
\label{eq:continuous_threshold}
\end{equation}
Thus, inference for an arbitrary hypothesized
population mean $\mu_0$ can be formulated in
terms of the normalized threshold one.

\subsection{Representation in terms of order statistics}
\label{sec:spacing_order_statistics}

To compare the auxiliary weighted means, consider
the increments $\Delta_i=x_{(i)}-x_{(i-1)}$
$(i=1,\ldots,n)$, where $x_{(0)}=0$, and the
upper-tail spacing sums
\[
W_h^*=\sum_{j=n-h+1}^n(1+G_j^*),
\qquad
V_h=\sum_{j=n-h+1}^n D_j
\quad (h=1,\ldots,n).
\]

\begin{proposition}[Order statistic representation]
\label{prop:spacing_order_statistics}
The auxiliary weighted means satisfy
\begin{align}
T_D(x)
&=\sum_{i=1}^n\Delta_i
\frac{W_{n-i+1}^*}{N},
\label{eq:discrete_increment_representation}\\
T_C(x)
&=\sum_{i=1}^n\Delta_i V_{n-i+1}.
\label{eq:continuous_increment_representation}
\end{align}
Moreover, $W_{1:n}^*$ has the joint distribution
of the order statistics of a simple random sample
without replacement from $\{1,\ldots,N\}$,
whereas $V_{1:n}$ has the joint distribution
of the order statistics of $n$ independent
standard uniform random variables.
\end{proposition}

\begin{proof}
Substituting $x_{(i)}=\sum_{j=1}^i\Delta_j$ into
the definition of $T_D(x)$ and interchanging
the order of summation gives
\[
T_D(x)
=
\frac1N\sum_{j=1}^n\Delta_j
\sum_{i=j}^n(1+G_i^*)
=
\sum_{j=1}^n\Delta_j
\frac{W_{n-j+1}^*}{N}.
\]
The continuous representation follows analogously.
The relationship between ranks and spacings gives
$W_h^*=N+1-R_{n-h+1}^*$.
Since reflection preserves the uniform distribution
over $\mathcal R_{N,n}$, we obtain
$W_{1:n}^*\overset{d}{=}R_{1:n}^*$.
Similarly, the continuous spacing representation
implies
$V_{1:n}\overset{d}{=}(1-U_{(n)},\ldots,1-U_{(1)})$.
Reflection also preserves the standard uniform
distribution, so that
$V_{1:n}\overset{d}{=}(U_{(1)},\ldots,U_{(n)})$.
\end{proof}

In our running example,
$(\Delta_1,\Delta_2,\Delta_3)=(0.2,0.1,0.4)$.
The auxiliary configuration $G_{0:3}^*=(0,0,0,5)$
corresponds to $R_{1:3}^*=(1,2,3)$ and hence
$W_{1:3}^*=(6,7,8)$.
The increment representation recovers
\[
T_D(Y)=0.2\frac{8}{8}
       +0.1\frac{7}{8}
       +0.4\frac{6}{8}
       =0.5875.
\]

For later use, define $W_0^*=V_0=0$.
The continuous spacing sums have marginal
distributions $V_h\sim\operatorname{Beta}(h,n-h+1)$
$(h=1,\ldots,n)$, whereas in the discrete case
\begin{equation}
\Pr_*(W_h^*\leq m)=\Pr(H_m\geq h)
\quad (h=1,\ldots,n;\ m=0,\ldots,N),
\label{eq:hypergeometric_spacing_identity}
\end{equation}
where $H_m\sim\operatorname{Hypergeom}(N,m,n)$
counts the number of sampled units among a
fixed subset of $m$ population units.
Besides facilitating stochastic comparisons
between the auxiliary weighted means, these
marginal representations yield explicit confidence
intervals for particular sample configurations.

\subsection{Validity under independent sampling
and limitations under SRSWOR}
\label{sec:spacing_statistic_validity}

As discussed in the introduction, the validity
of the continuous statistic under independent
sampling was conjectured by \citet{Gaffke2005}
and subsequently established by
\citet{VlassisThomas2026} in the following
general form.

\begin{theorem}[Vlassis and Thomas]
\label{thm:gaffke_validity}
Let $X_1,\ldots,X_n$ be independent nonnegative
random variables satisfying $E(X_i)\leq1$
$(i=1,\ldots,n)$.
Then, for every $0\leq\alpha\leq1$,
\[
\Pr\{K(X_{1:n})\leq\alpha\}\leq\alpha.
\]
\end{theorem}

Consequently, if $X_1,\ldots,X_n$ are independent
nonnegative random variables with common mean
$\mu$, then $K(X_{1:n}/\mu_0)$ is a valid $p$-value
for testing $H_0:\mu\leq\mu_0$ against
$H_1:\mu>\mu_0$, where $\mu_0>0$.
Although this result applies directly to sampling
with replacement from a nonnegative finite
population, the following examples demonstrate
that neither $K$ nor $K_{N,n}$ is generally valid
under SRSWOR.

\begin{example}[Failure of validity of the continuous statistic]
\label{ex:continuous_invalidity}
Consider the mean-one population consisting of
$N-1$ zeros and a single value equal to $N$,
and suppose that $2\leq n\leq N$.
The sample contains the nonzero value with
probability $n/N$.
For this sample configuration, the auxiliary
distribution of $T_C(Y)$ is that of $NV_1$, where
$V_1\sim\operatorname{Beta}(1,n)$.
Consequently,
\[
K(Y_{1:n})
=
1-\left(1-\frac1N\right)^n
=\alpha_{N,n},
\]
where $\alpha_{N,n}$ denotes the resulting
significance level.
Otherwise, the sample consists entirely of zeros
and $K(Y_{1:n})=1$. Hence,
\[
\Pr_d\{K(Y_{1:n})\leq\alpha_{N,n}\}
=
\frac nN
>
\alpha_{N,n},
\]
showing that the continuous statistic is not
generally valid under SRSWOR.
\end{example}

\begin{example}[Failure of validity of the discrete statistic]
\label{ex:discrete_invalidity}
For $N\geq6$, consider the mean-one population
\[
y_{1:N}
=
\frac{N}{60}
(\underbrace{0,\ldots,0}_{N-3},13,16,31),
\]
and let $n=2$.
If the sample contains the largest population
value, the auxiliary acceptance event requires
$31(1+G_2^*)\leq60$, and hence $G_2^*=0$.
Therefore, $K_{N,2}(Y_{1:2})
\leq\Pr_*(G_2^*=0)=2/N$.

Alternatively, if the sample consists of the two
smaller positive values, the auxiliary acceptance
event is determined by $13p+16q\leq60$ and
$p+q\leq N$, where $p=1+G_1^*$ and $q=1+G_2^*$.
There are exactly five admissible pairs of positive
integers, namely $(1,1)$, $(2,1)$, $(3,1)$,
$(1,2)$ and $(2,2)$.
Each pair determines a unique auxiliary spacing
configuration, since $G_0^*=N-p-q$.
Consequently, on this sampling event,
$K_{N,2}(Y_{1:2})=10/\{N(N-1)\}\leq2/N$.
Since the two sampling events are disjoint
and have probabilities $2/N$ and
$2/\{N(N-1)\}$, respectively, it follows that
\[
\Pr_d\left\{K_{N,2}(Y_{1:2})\leq\frac2N\right\}
\geq
\frac2N+\frac1{\binom{N}{2}}
=
\frac2{N-1}
>
\frac2N.
\]
Thus, the discrete statistic is not generally
valid under SRSWOR either.
\end{example}

Examples~\ref{ex:continuous_invalidity}
and~\ref{ex:discrete_invalidity} reveal that
accounting for the marginal distribution of
the sampling spacings is insufficient to
guarantee validity.
Rather than calibrating the rejection probabilities
of the original statistics, we next develop
corrections based on modifying the hypothesized
population mean.

\section{Finite-population validity via threshold correction}
\label{sec:universal_threshold_correction}

\subsection{Continuous threshold correction}
\label{sec:continuous_threshold_correction}
\label{sec:sampling_domination}

The examples in the preceding section establish
the need for a validity correction under SRSWOR.
Rather than adjusting the nominal significance
level, we propose modifying the hypothesized
population mean.
The key observation is that a sample drawn without
replacement can be dominated coordinatewise by
a collection of independent random variables,
allowing us to exploit the validity result
of \citet{VlassisThomas2026}.

Recall the correction factor
$c_{N,n}=(N-n+1)/N=1-(n-1)/N$ introduced in
Section~\ref{sec:introduction}.
The following lemma establishes its connection
with stochastic domination of sampling designs.

\begin{lemma}[Stochastic domination of sampling designs]
\label{lem:sampling_stochastic_domination}
Let $Y_{1:n}$ be a simple random sample without
replacement from a fixed nonnegative population
$y_{1:N}$.
There exists a coupling of $Y_{1:n}$ with
independent random variables $X'_1,\ldots,X'_n$,
each distributed as the value of a unit selected
uniformly from the largest $N-n+1$ population
units, such that $Y_i\leq X'_i$ almost surely
$(i=1,\ldots,n)$.
Consequently, the independent random variables
$X_i=c_{N,n}X'_i$ satisfy
\[
c_{N,n}Y_i\leq X_i,
\qquad
E(X_i)\leq\mu_N
\quad (i=1,\ldots,n),
\]
where the first inequality holds almost surely.
\end{lemma}

\begin{proof}
Let $U_1,\ldots,U_n$ be independent standard
uniform random variables.
At the $i$th draw, order the remaining
$N-i+1$ population units and select the unit
whose rank among them is
$J_i=\lceil(N-i+1)U_i\rceil$.
This generates a simple random sample without
replacement in its order of extraction.

Since exactly $i-1$ units have been removed,
the selected unit has rank at most $J_i+i-1$
in the original ordered population.
Moreover, since $i\leq n$ and $0<U_i<1$
almost surely,
\[
\begin{aligned}
J_i+i-1
&=\lceil(N-i+1)U_i+i-1\rceil\\
&\leq n-1+\lceil(N-n+1)U_i\rceil.
\end{aligned}
\]
Thus, defining
\[
X'_i=
y_{\left(n-1+\lceil(N-n+1)U_i\rceil\right)}
\]
ensures that $Y_i\leq X'_i$ almost surely.
By construction, the variables $X'_1,\ldots,X'_n$
are independent and each is distributed as the
value of a unit selected uniformly from the
largest $N-n+1$ population units.
Finally, by nonnegativity of the population values,
\[
E(X_i)
=c_{N,n}E(X'_i)
=\frac1N\sum_{j=n}^N y_{(j)}
\leq\mu_N.
\]
\end{proof}

The lemma provides precisely the two ingredients
required to transfer the validity of Gaffke's
statistic to the without-replacement setting:
coordinatewise domination and control of the
expectations of the dominating independent
random variables.

\begin{theorem}[Continuous threshold correction]
\label{thm:continuous_threshold_correction}
Let $Y_{1:n}$ be a simple random sample without
replacement from an arbitrary fixed nonnegative
population of size $N$.
For any $\mu_0>0$, define
\begin{equation}
p_C(Y;\mu_0)
=
K\left(\frac{c_{N,n}Y_{1:n}}{\mu_0}\right)
=
\Pr_*\left\{
T_C(Y)\leq\frac{\mu_0}{c_{N,n}}
\right\}.
\label{eq:corrected_continuous_threshold}
\end{equation}
Then $p_C(Y;\mu_0)$ is a valid $p$-value for
testing $H_0:\mu_N\leq\mu_0$ against
$H_1:\mu_N>\mu_0$, that is,
\[
\Pr_d\{p_C(Y;\mu_0)\leq\alpha\}
\leq\alpha
\]
for every $\mu_N\leq\mu_0$ and
$0\leq\alpha\leq1$.
\end{theorem}

\begin{proof}
By Lemma~\ref{lem:sampling_stochastic_domination},
there exist independent nonnegative random
variables $X_1,\ldots,X_n$ satisfying
$c_{N,n}Y_i\leq X_i$ almost surely and
$E(X_i)\leq\mu_N\leq\mu_0$.
Since $K$ is coordinatewise nonincreasing,
\[
K\left(\frac{c_{N,n}Y_{1:n}}{\mu_0}\right)
\geq
K\left(\frac{X_{1:n}}{\mu_0}\right).
\]
The result follows from
Theorem~\ref{thm:gaffke_validity}, since
$X_1/\mu_0,\ldots,X_n/\mu_0$ are independent
nonnegative random variables with expectations
bounded by one.
The second equality in
\eqref{eq:corrected_continuous_threshold}
follows from \eqref{eq:continuous_threshold}.
\end{proof}

The transfer argument is not specific to the
spacing statistic: it relies only on coordinatewise
monotonicity and validity under independent
sampling of nonnegative random variables with
bounded expectations.

The correction can therefore be interpreted
either as a contraction of the observed sample
by $c_{N,n}$ or, equivalently, as an inflation
of the hypothesized mean by $1/c_{N,n}$.
Importantly, it depends only on the population
and sample sizes, requires no knowledge of the
population variance, and preserves the nominal
significance level.

\subsection{Discrete threshold correction}
\label{sec:discrete_threshold_correction}
\label{sec:auxiliary_mean_coupling}

To extend the preceding construction to the
discrete statistic $K_{N,n}$, we exploit the
order statistic representations of the auxiliary
weighted means established in
Proposition~\ref{prop:spacing_order_statistics}.
These representations allow the coupling of
sampling designs to be applied directly to
the auxiliary distributions.

\begin{proposition}[Coupling of auxiliary weighted means]
\label{prop:auxiliary_threshold_coupling}
For every fixed nonnegative vector $x_{1:n}$,
there exists a coupling of $T_C(x)$ and $T_D(x)$
such that, almost surely,
\begin{equation}
T_D(x)\leq c_{N,n}T_C(x)+fx_{(n)}.
\label{eq:auxiliary_threshold_coupling}
\end{equation}
\end{proposition}

\begin{proof}
By Proposition~\ref{prop:spacing_order_statistics},
$W_{1:n}^*$ has the joint distribution of the
order statistics of a simple random sample
without replacement from $\{1,\ldots,N\}$.
Applying the coupling constructed in
Lemma~\ref{lem:sampling_stochastic_domination}
to this population and ordering the coupled
samples gives, almost surely,
\[
W_h^*
\leq n-1+\lceil(N-n+1)U_{(h)}\rceil
\quad (h=1,\ldots,n),
\]
where $U_{(1)},\ldots,U_{(n)}$ are the order
statistics of $n$ independent standard uniform
random variables.
Since $\lceil u\rceil\leq u+1$ and $V_{1:n}$
has the same joint distribution as these uniform
order statistics, we can choose a coupling
such that, almost surely,
\[
\frac{W_h^*}{N}\leq f+c_{N,n}V_h
\quad (h=1,\ldots,n).
\]
Recall that the increments
$\Delta_i=x_{(i)}-x_{(i-1)}$ are nonnegative,
with $x_{(0)}=0$.
Using the representations in
\eqref{eq:discrete_increment_representation}
and \eqref{eq:continuous_increment_representation}
therefore gives
\[
\begin{aligned}
T_D(x)
&=\sum_{i=1}^n\Delta_i\frac{W_{n-i+1}^*}{N}\\
&\leq\sum_{i=1}^n\Delta_i
\left(f+c_{N,n}V_{n-i+1}\right)\\
&=fx_{(n)}+c_{N,n}T_C(x).
\end{aligned}
\]
\end{proof}

Inequality~\eqref{eq:auxiliary_threshold_coupling}
suggests an additive threshold correction for
the discrete statistic, in contrast to the
multiplicative correction of the continuous
construction.

\begin{theorem}[Discrete threshold correction]
\label{thm:discrete_threshold_correction}
Let $Y_{1:n}$ be a simple random sample without
replacement from an arbitrary fixed nonnegative
population of size $N$.
For any $\mu_0>0$, define
\begin{equation}
\begin{aligned}
p_D(Y;\mu_0)
&=
K_{N,n}\left(
\frac{Y_{1:n}}{\mu_0+fY_{(n)}}
\right)\\
&=
\Pr_*\{T_D(Y)\leq\mu_0+fY_{(n)}\}.
\end{aligned}
\label{eq:corrected_discrete_threshold}
\end{equation}
Then $p_D(Y;\mu_0)$ is a valid $p$-value for
testing $H_0:\mu_N\leq\mu_0$ against
$H_1:\mu_N>\mu_0$, that is,
\[
\Pr_d\{p_D(Y;\mu_0)\leq\alpha\}
\leq\alpha
\]
for every $\mu_N\leq\mu_0$ and
$0\leq\alpha\leq1$.
\end{theorem}

\begin{proof}
Conditional on the observed sample,
Proposition~\ref{prop:auxiliary_threshold_coupling}
establishes the existence of a coupling satisfying
$T_D(Y)\leq c_{N,n}T_C(Y)+fY_{(n)}$ almost surely.
Consequently,
\[
\Pr_*\{T_D(Y)\leq\mu_0+fY_{(n)}\}
\geq
\Pr_*\{c_{N,n}T_C(Y)\leq\mu_0\}.
\]
Combining this inequality with
\eqref{eq:corrected_continuous_threshold}
and \eqref{eq:corrected_discrete_threshold}
gives
\begin{equation}
p_C(Y;\mu_0)\leq p_D(Y;\mu_0).
\label{eq:corrected_pvalue_comparison}
\end{equation}
The conclusion follows from
Theorem~\ref{thm:continuous_threshold_correction}.
\end{proof}

Unlike the continuous correction, the discrete
threshold adjustment depends on the largest
observed value.
For populations supported on a known interval
$[0,b]$, it satisfies $fY_{(n)}\leq fb$;
in particular, it is bounded by the sampling
fraction for populations supported on $[0,1]$.

Both constructions thus provide valid
nonasymptotic tests for arbitrary nonnegative
finite populations without adjusting the
nominal significance level.
Moreover, inequality~\eqref{eq:corrected_pvalue_comparison}
holds for every nonnegative sample configuration
and every $\mu_0>0$.
Consequently, whenever the corrected discrete
procedure rejects the null hypothesis at a given
significance level, so does the corrected
continuous procedure.
Its power is therefore no smaller than that of
the corrected discrete procedure against every
alternative.
Inverting these tests, as developed in the
following section, yields a corresponding
comparison between the two spacing-based
confidence intervals.

\section{Nonasymptotic confidence intervals}
\label{sec:bilateral_confidence_intervals}

\subsection{Inversion of the corrected tests}
\label{sec:inversion_corrected_tests}

We now invert the tests developed in
Section~\ref{sec:universal_threshold_correction}
to obtain confidence intervals for the
finite-population mean.
For $0<\gamma<1$ and a fixed nonnegative
vector $x_{1:n}$, denote the lower
$\gamma$-quantiles of the auxiliary weighted
means by
\[
\begin{aligned}
Q_\gamma(x)
&=\inf\{t:\Pr_*(T_C(x)\leq t)\geq\gamma\},\\
Q_{N,n,\gamma}(x)
&=\inf\{t:\Pr_*(T_D(x)\leq t)\geq\gamma\}.
\end{aligned}
\]
By \eqref{eq:corrected_continuous_threshold}
and \eqref{eq:corrected_discrete_threshold},
both corrected $p$-values can be expressed as
$p_j(x;\mu_0)=\Pr_*\{A_j(x)\leq\mu_0\}$
$(j\in\{C,D\})$, in terms of the corrected
auxiliary variables
\[
A_C(x)=c_{N,n}T_C(x),
\qquad
A_D(x)=T_D(x)-fx_{(n)}.
\]
Their lower $\gamma$-quantiles are therefore
\[
L_{C,\gamma}(x)=c_{N,n}Q_\gamma(x),
\qquad
L_{D,\gamma}(x)=Q_{N,n,\gamma}(x)-fx_{(n)}.
\]
The validity of the corrected tests implies
that these quantities provide lower confidence
bounds for arbitrary nonnegative finite
populations. For populations supported on
$[0,1]$, corresponding upper confidence bounds
are obtained by applying the same construction
to the complementary population $1-y_{1:N}$,
whose mean is $1-\mu_N$, where the transformation
is understood componentwise.

\begin{theorem}[Nonasymptotic confidence intervals]
\label{thm:bilateral_confidence_intervals}
Let $Y_{1:n}$ be a simple random sample without
replacement from a fixed population
$y_{1:N}\in[0,1]^N$.
For $0<\alpha<1$, set $\gamma=\alpha/2$.
Define the continuous-spacing interval
\[
I_C(Y)=
\left[
c_{N,n}Q_\gamma(Y),\,
1-c_{N,n}Q_\gamma(1-Y)
\right]
\]
and the discrete-spacing interval
\[
I_D(Y)=
\left[
Q_{N,n,\gamma}(Y)-fY_{(n)},\,
1-Q_{N,n,\gamma}(1-Y)+f(1-Y_{(1)})
\right].
\]
Then $\Pr_d\{\mu_N\in I_j(Y)\}\geq1-\alpha$
for $j\in\{C,D\}$.
\end{theorem}

\begin{proof}
By the definition of the lower quantile,
for any $\mu_0>0$,
\[
\begin{aligned}
\{L_{j,\gamma}(Y)>\mu_0\}
&=\{\Pr_*(A_j(Y)\leq\mu_0)<\gamma\}\\
&=\{p_j(Y;\mu_0)<\gamma\}.
\end{aligned}
\]
Setting $\mu_0=\mu_N$ and using the validity
of the corrected $p$-values yields
$\Pr_d\{L_{j,\gamma}(Y)>\mu_N\}\leq\gamma$.
Applying the same argument to the complementary
population gives
$\Pr_d\{L_{j,\gamma}(1-Y)>1-\mu_N\}\leq\gamma$.
Consequently, by Bonferroni's inequality,
\[
\begin{aligned}
\Pr_d\{\mu_N\notin I_j(Y)\}
&\leq
\Pr_d\{L_{j,\gamma}(Y)>\mu_N\}\\
&\quad+
\Pr_d\{L_{j,\gamma}(1-Y)>1-\mu_N\}\\
&\leq2\gamma=\alpha.
\end{aligned}
\]
The boundary cases $\mu_N=0$ and $\mu_N=1$
follow directly, since the corresponding
populations are constant.
\end{proof}

Both intervals depend only on the observed
sample, the population size and the nominal
confidence level. In particular, neither
requires knowledge of the population variance
or distributional assumptions beyond the
specified population support.

\subsection{Deterministic refinement and interval inclusion}
\label{sec:deterministic_interval_intersection}

For a population supported on $[0,1]$,
the observed sample provides the deterministic
bounds $\sum_{i=1}^n Y_i\leq N\mu_N
\leq\sum_{i=1}^n Y_i+N-n$.
Consequently, the interval
\begin{equation}
I_{\mathrm{det}}(Y)
=
[f\overline Y_n,\,
 f\overline Y_n+1-f]
\label{eq:deterministic_confidence_interval}
\end{equation}
contains $\mu_N$ for every sampling configuration.
Both spacing-based intervals can therefore be
refined by taking
$I_j^\dagger(Y)=I_j(Y)\cap I_{\mathrm{det}}(Y)$
$(j\in\{C,D\})$.
This refinement preserves their coverage
probabilities and cannot increase their lengths.
In particular,
\[
I_C^\dagger(Y)=
\left[
\begin{aligned}
&\max\{f\overline Y_n,c_{N,n}Q_\gamma(Y)\},\\
&\min\{f\overline Y_n+1-f,
       1-c_{N,n}Q_\gamma(1-Y)\}
\end{aligned}
\right].
\]
When $n=N$, the deterministic interval reduces
to the singleton $\{\overline Y_N\}$, as the
population mean is known exactly.

The stochastic comparison underlying the
threshold corrections also establishes a
pointwise comparison between the two
confidence intervals.

\begin{proposition}[Interval inclusion]
\label{prop:confidence_interval_inclusion}
For every fixed sample $x_{1:n}\in[0,1]^n$,
$I_C(x)\subseteq I_D(x)$ and, consequently,
$I_C^\dagger(x)\subseteq I_D^\dagger(x)$.
\end{proposition}

\begin{proof}
By Proposition~\ref{prop:auxiliary_threshold_coupling},
the corrected auxiliary variables can be coupled
so that
$A_D(x)=T_D(x)-fx_{(n)}
\leq c_{N,n}T_C(x)=A_C(x)$ almost surely.
Their lower quantiles therefore satisfy
$L_{D,\gamma}(x)\leq L_{C,\gamma}(x)$.
Applying the same inequality to $1-x$ gives
$1-L_{C,\gamma}(1-x)\leq1-L_{D,\gamma}(1-x)$,
establishing the inclusion $I_C(x)\subseteq I_D(x)$.
The inclusion of the refined intervals follows
by intersection with the same deterministic
interval.
\end{proof}

The exact-quantile intervals and their deterministic
refinements are nonempty. Indeed, by exchangeability,
we can use the same Dirichlet weights for the
unordered vectors $x$ and $1-x$, giving
$A_C(x)+A_C(1-x)=c_{N,n}(1-D_0)\leq c_{N,n}$
almost surely. The events that these variables
are at least their respective lower
$\gamma$-quantiles each have probability at
least $1-\gamma$, and therefore have positive
joint probability since $\gamma<1/2$. Hence,
$L_{C,\gamma}(x)+L_{C,\gamma}(1-x)\leq c_{N,n}\leq1$.
Moreover, $A_C(x)\leq c_{N,n}x_{(n)}
\leq1-f+f\overline x_n$, where the second
inequality follows from $x_{(n)}\leq1$ and
$x_{(n)}\leq n\overline x_n$.
The corresponding inequality for $1-x$ ensures
that $I_C^\dagger(x)$ is also nonempty.
By interval inclusion, the same conclusions hold
for the discrete construction.

Under the proposed corrections, the
continuous-spacing interval is thus no longer
than its discrete counterpart for every observed
sample configuration. In particular,
$E_d(|I_C^\dagger(Y)|)
\leq E_d(|I_D^\dagger(Y)|)$.
This result motivates our subsequent focus on
the continuous construction, although it does
not preclude the existence of sharper discrete
intervals based on alternative validity
corrections.

\subsection{Monte Carlo implementation with guaranteed coverage}
\label{sec:monte_carlo_confidence_intervals}

For general sample configurations, the auxiliary
quantiles may not be available in closed form.
Replacing them by conventional Monte Carlo
quantile estimates does not automatically
preserve the coverage guarantee.
We show that an appropriate choice of the
auxiliary order statistic ensures nonasymptotic
validity even when the number of simulations
is finite.

\begin{lemma}[Monte Carlo inversion of a valid $p$-value]
\label{lem:monte_carlo_inversion}
Let $p(Y)$ be a valid $p$-value, satisfying
$\Pr\{p(Y)\leq u\}\leq u$ for every $0\leq u\leq1$.
Suppose that, conditional on $Y$,
$S_B\mid Y\sim\operatorname{Bin}(B,p(Y))$.
Then, for every integer $1\leq r\leq B$,
\[
\Pr(S_B<r)\leq\frac{r}{B+1}.
\]
\end{lemma}

\begin{proof}
Let $g_r(u)=\Pr\{\operatorname{Bin}(B,u)<r\}$.
Since $g_r$ is nonincreasing and $p(Y)$
stochastically dominates a standard uniform
random variable,
\[
\begin{aligned}
\Pr(S_B<r)
&=E\{g_r(p(Y))\}
\leq\int_0^1 g_r(u)\,\mathrm{d}u\\
&=\sum_{k=0}^{r-1}\binom Bk
\int_0^1u^k(1-u)^{B-k}\,\mathrm{d}u
=\frac{r}{B+1}.
\end{aligned}
\]
\end{proof}

For a fixed sample $x_{1:n}$, let
$A_j^{(1)}(x),\ldots,A_j^{(B)}(x)$ be independent
realizations of $A_j(x)$, for $j\in\{C,D\}$.
Set
\[
r=\lfloor(B+1)\gamma\rfloor,
\qquad \gamma=\alpha/2,
\]
where $B$ is sufficiently large that $r\geq1$,
and denote the $r$th order statistic of these
realizations by
$\widehat L_{j,\gamma,B}(x)=A_{j,(r)}(x)$.
Since the corrections are increasing affine
transformations of the original auxiliary
weighted means, we have
\[
\begin{aligned}
\widehat L_{C,\gamma,B}(x)
&=c_{N,n}\widehat Q_{\gamma,B}(x),\\
\widehat L_{D,\gamma,B}(x)
&=\widehat Q_{N,n,\gamma,B}(x)-fx_{(n)},
\end{aligned}
\]
where $\widehat Q_{\gamma,B}(x)$ and
$\widehat Q_{N,n,\gamma,B}(x)$ are the $r$th
order statistics of $B$ independent realizations
of $T_C(x)$ and $T_D(x)$, respectively.

\begin{theorem}[Monte Carlo confidence intervals]
\label{thm:monte_carlo_confidence_intervals}
Under the assumptions of
Theorem~\ref{thm:bilateral_confidence_intervals},
and with $B$ and $r$ as above, define
\[
\widehat I_{j,B}(Y)=
\left[
\widehat L_{j,\gamma,B}(Y),\,
1-\widehat L_{j,\gamma,B}(1-Y)
\right]
\quad (j\in\{C,D\}).
\]
Then
\[
\Pr_{d,\mathrm{MC}}
\{\mu_N\in\widehat I_{j,B}(Y)\}
\geq1-\frac{2r}{B+1}
\geq1-\alpha,
\]
where $\Pr_{d,\mathrm{MC}}$ denotes probability
with respect to the joint randomness of the
sampling design and the auxiliary simulations.
\end{theorem}

\begin{proof}
Suppose first that $0<\mu_N<1$.
For $j\in\{C,D\}$, let
$S_{j,B}(Y)=\sum_{b=1}^B
\mathbf1\{A_j^{(b)}(Y)\leq\mu_N\}$.
Conditional on $Y$, this quantity satisfies
$S_{j,B}(Y)\mid Y
\sim\operatorname{Bin}(B,p_j(Y;\mu_N))$.
By the definition of the $r$th order statistic,
\[
\{\widehat L_{j,\gamma,B}(Y)>\mu_N\}
=
\{S_{j,B}(Y)<r\}.
\]
Since $p_j(Y;\mu_N)$ is a valid $p$-value,
Lemma~\ref{lem:monte_carlo_inversion} yields
$\Pr_{d,\mathrm{MC}}
\{\widehat L_{j,\gamma,B}(Y)>\mu_N\}
\leq r/(B+1)$.
Applying the same argument to the complementary
population and using Bonferroni's inequality
establishes the result.
As before, the cases $\mu_N=0$ and $\mu_N=1$
follow directly, since the corresponding
populations are constant.
\end{proof}

Importantly, the auxiliary simulations used
for the two endpoints need not be independent
of each other. Independence is required only
across the $B$ replications within each marginal
auxiliary simulation scheme, conditional on the
observed sample.

Both auxiliary distributions can be simulated
directly using the representations established
in Section~\ref{sec:spacing_statistics}.
For the continuous construction, generate
independent standard exponential random variables
$E_0,\ldots,E_n$ and compute
\[
T_C(x)=
\frac{\sum_{i=1}^n E_i x_{(i)}}
{\sum_{i=0}^n E_i}.
\]
For the discrete construction, draw a simple
random sample without replacement of size $n$
from $\{1,\ldots,N\}$, denote its ordered values
by $R_1^*<\cdots<R_n^*$ and set $R_{n+1}^*=N+1$.
The corresponding auxiliary weighted mean is
\[
T_D(x)=
\frac1N\sum_{i=1}^n
(R_{i+1}^*-R_i^*)x_{(i)}.
\]
Repeating either construction independently
$B$ times and retaining the $r$th smallest
value yields the required Monte Carlo quantile.
The same auxiliary weights may be used to
evaluate the weighted means associated with
both $x$ and $1-x$.

When the auxiliary quantile function can be
evaluated directly, it is unnecessary to generate
all $B$ realizations.
Indeed, if $F$ denotes the auxiliary cumulative
distribution function and $F^{-1}$ its generalized
inverse, then the $r$th order statistic satisfies
\begin{equation}
T_{(r)}\overset{d}{=}F^{-1}(U),
\qquad
U\sim\operatorname{Beta}(r,B+1-r).
\label{eq:direct_mc_order_statistic}
\end{equation}
This representation remains valid for discrete
and degenerate distributions.
Since it preserves the conditional marginal
distribution of each Monte Carlo endpoint,
the coverage guarantee in
Theorem~\ref{thm:monte_carlo_confidence_intervals}
continues to hold.
We exploit this representation for binary and
constant sample configurations in the following
section.

As in the exact-quantile construction, Monte Carlo
intervals can be refined by taking
$\widehat I_{j,B}^\dagger(Y)
=\widehat I_{j,B}(Y)\cap I_{\mathrm{det}}(Y)$.
For numerical implementation, whenever an
intersection is empty, we report
$I_{\mathrm{det}}(Y)$ instead, which can only
increase the coverage probability.
In the census case $n=N$, we report
$\{\overline Y_N\}$ directly.
The interval inclusion established in
Proposition~\ref{prop:confidence_interval_inclusion}
concerns exact auxiliary quantiles and need not
hold when the continuous and discrete Monte Carlo
quantiles are simulated separately.
Replacing empty intersections by the deterministic
interval may also affect pointwise comparisons
of interval lengths, but the finite-sample
coverage guarantees remain valid.

\section{Properties of the proposed intervals}
\label{sec:interval_properties}

\subsection{Binary populations}
\label{sec:binary_population_example}
We now investigate the properties of the proposed
intervals constructed from exact auxiliary quantiles.
Binary and constant sample configurations admit
explicit expressions that illustrate their
finite-sample behavior and help characterize
the cost of the threshold correction.

Suppose that $y_{1:N}\in\{0,1\}^N$ and let
$m=\sum_{i=1}^N y_i$, so that $\mu_N=m/N$.
Under SRSWOR, the number of sampled ones satisfies
$H=\sum_{i=1}^n Y_i\sim\operatorname{Hypergeom}(N,m,n)$.
Conditional on $H=h$, the auxiliary weighted
means reduce to $T_C(Y)\overset{d}{=}V_h$
and $T_D(Y)\overset{d}{=}W_h^*/N$.
Recall from Section~\ref{sec:spacing_order_statistics}
that $V_h\sim\operatorname{Beta}(h,n-h+1)$
$(h=1,\ldots,n)$, with $V_0=W_0^*=0$.

For $\gamma=\alpha/2$, write $q_0(\gamma)=0$
and $q_h(\gamma)=F^{-1}_{h,n-h+1}(\gamma)$
$(h=1,\ldots,n)$, where $F^{-1}_{a,b}$ denotes the
quantile function of a $\operatorname{Beta}(a,b)$
distribution. Similarly, define
\[
q_{N,n,h}(\gamma)
=
\frac1N\min\left\{
k\in\{0,\ldots,N\}:
\Pr_*(W_h^*\leq k)\geq\gamma
\right\}.
\]
For $h=1,\ldots,n$, this quantity can be
evaluated directly using the hypergeometric
identity \eqref{eq:hypergeometric_spacing_identity},
whereas $q_{N,n,0}(\gamma)=0$.
The proposed intervals therefore become
\[
I_C(h)=
[c_{N,n}q_h(\gamma),\,
1-c_{N,n}q_{n-h}(\gamma)]
\]
and
\[
I_D(h)=
\left[
\begin{aligned}
&q_{N,n,h}(\gamma)-f\mathbf1\{h>0\},\\
&1-q_{N,n,n-h}(\gamma)+f\mathbf1\{h<n\}
\end{aligned}
\right],
\]
which can be refined by intersection with the
deterministic interval
$I_{\mathrm{det}}(h)=[h/N,(h+N-n)/N]$.

When the binary population support is known
in advance, inversion of the hypergeometric
distribution yields the exact equal-tailed
interval
\begin{equation}
I_{\mathrm{HG}}(h)
=
[q_{N,n,h}(\gamma),\,
1-q_{N,n,n-h}(\gamma)].
\label{eq:binary_hypergeometric_interval}
\end{equation}
For example, when $N=1000$, $n=50$, $h=15$
and $\alpha=0.05$, the resulting intervals are
$I_C^\dagger(h)=[0.1699,0.4732]$,
$I_D^\dagger(h)=[0.1320,0.4920]$ and
$I_{\mathrm{HG}}(h)=[0.1820,0.4420]$.
The continuous interval is contained in the
discrete interval, as established in
Proposition~\ref{prop:confidence_interval_inclusion},
whereas the shorter hypergeometric interval
exploits additional knowledge of the population
support.

For any interval $I(h)$ determined by the
number of sampled ones, its coverage probability
and expected length can be evaluated exactly as
\[
\begin{aligned}
C_{N,n,m}(I)
&=\sum_{h=0}^n p_h\mathbf1\{m/N\in I(h)\},\\
W_{N,n,m}(I)
&=\sum_{h=0}^n p_h|I(h)|,
\end{aligned}
\]
where
\[
p_h=
\frac{\binom mh\binom{N-m}{n-h}}{\binom Nn},
\]
with binomial coefficients outside their admissible
ranges interpreted as zero.
Exact evaluations for binary populations with
$\mu_N=0.3$ and several choices of $N$ and $n$,
after intersecting all intervals with
$I_{\mathrm{det}}(h)$, are reported in
Table~\ref{tab:binary_exact_assessment} of the
Supplementary Material.
They illustrate the conservativeness of the
proposed corrections, the advantage of the
continuous construction over its discrete
counterpart, and the benefits of exploiting
additional knowledge of the population support.

\subsection{Constant sample configurations}
\label{sec:constant_sample_configurations}

Consider an observed sample configuration
$x_1=\cdots=x_n=\theta$, where $0\leq\theta\leq1$.
Such a configuration does not necessarily imply
that the underlying population is constant.
For the continuous construction,
$T_C(x)=\theta(1-D_0)$, where
$1-D_0\sim\operatorname{Beta}(n,1)$.
Consequently, $Q_\gamma(x)=\theta\gamma^{1/n}$
and $Q_\gamma(1-x)=(1-\theta)\gamma^{1/n}$.
Similarly, for the discrete construction,
$T_D(x)=\theta W_n^*/N$, yielding
$Q_{N,n,\gamma}(x)=\theta q_{N,n,n}(\gamma)$.

Writing $a_{N,n,\gamma}=c_{N,n}\gamma^{1/n}$
and $b_{N,n,\gamma}=q_{N,n,n}(\gamma)-f$,
the resulting intervals are
\[
\begin{aligned}
I_C(x)
&=[\theta a_{N,n,\gamma},\,
1-(1-\theta)a_{N,n,\gamma}],\\
I_D(x)
&=[\theta b_{N,n,\gamma},\,
1-(1-\theta)b_{N,n,\gamma}].
\end{aligned}
\]
In particular, the length of the continuous
interval is
\begin{equation}
|I_C(x)|=1-c_{N,n}\gamma^{1/n}.
\label{eq:constant_continuous_length}
\end{equation}

Since the deterministic interval for a constant
sample is $I_{\mathrm{det}}(x)
=[f\theta,1-f(1-\theta)]$,
the refined continuous interval becomes
$I_C^\dagger(x)=[\theta a_{N,n,\gamma}^\dagger,\,
1-(1-\theta)a_{N,n,\gamma}^\dagger]$, where
$a_{N,n,\gamma}^\dagger
=\max\{f,c_{N,n}\gamma^{1/n}\}$.
Its length is therefore
\begin{equation}
|I_C^\dagger(x)|
=
\min\{1-f,1-c_{N,n}\gamma^{1/n}\}.
\label{eq:constant_refined_continuous_length}
\end{equation}
Analogously, the refined discrete interval
has length
$|I_D^\dagger(x)|
=1-\max\{f,q_{N,n,n}(\gamma)-f\}$.
Both lengths are independent of the common
observed value $\theta$.
If the entire population is constant, every
possible sample yields the same exact-quantile
intervals, their coverage probabilities equal
one, and their expected lengths are given
directly by these expressions.

The constant population provides a particularly
transparent illustration of the asymptotic
effect of the threshold correction.
For fixed $\alpha$, write
$\ell_\alpha=\log(2/\alpha)$. Then
$\gamma^{1/n}=\exp(-\ell_\alpha/n)
=1-\ell_\alpha/n+O(n^{-2})$.
Substituting this expansion into
\eqref{eq:constant_continuous_length} gives
\[
|I_C(x)|
=
\frac{n-1}{N}
+\frac{c_{N,n}\ell_\alpha}{n}
+O(n^{-2}).
\]
Consider a sequence of constant finite populations
with $n\to\infty$ and $f=n/N\to0$.
In this regime, the deterministic refinement
is eventually inactive, and
\[
|I_C^\dagger(x)|
=
f+\frac{\ell_\alpha}{n}+o(f+n^{-1}).
\]
Thus, the leading term of the interval length
depends on the relative magnitudes of $f$
and $n^{-1}$.
If $n^2/N\to0$, then
$n|I_C^\dagger(x)|\to\ell_\alpha$,
whereas if $n^2/N\to\lambda$, with
$0<\lambda<\infty$,
then $n|I_C^\dagger(x)|\to\ell_\alpha+\lambda$.
Finally, if $n^2/N\to\infty$ while $f\to0$,
the correction dominates the original interval
length, with $|I_C^\dagger(x)|/f\to1$.
Hence, in the vanishing-sampling-fraction
regime, the correction preserves the leading
term of the uncorrected interval length only
when $n^2/N\to0$.

The effect is more pronounced under a fixed
nonvanishing sampling fraction.
Indeed, if $f\to f_0$, with $0<f_0<1$,
as $n\to\infty$, then
\eqref{eq:constant_refined_continuous_length}
implies
\[
|I_C^\dagger(x)|\longrightarrow
\min\{f_0,1-f_0\}.
\]
Thus, even for a constant population, the
proposed interval does not shrink to a
singleton in this regime.
This behaviour constitutes a limitation of
the particular threshold correction developed
here.

\subsection{The cost of finite-population validity}
\label{sec:cost_of_validity}

The preceding analysis suggests that the
sampling fraction may play a substantial role
in determining the efficiency of the proposed
interval. To quantify this effect for general
sample configurations $x_{1:n}\in[0,1]^n$,
consider the uncorrected continuous-spacing
interval
\begin{equation}
I_C^0(x)
=
[Q_\gamma(x),\,1-Q_\gamma(1-x)].
\label{eq:uncorrected_continuous_interval}
\end{equation}

The argument establishing the nonemptiness of
$I_C(x)$ also applies with $c_{N,n}$ replaced by
one, so that $I_C^0(x)$ is nonempty.
Although valid under independent sampling from
bounded populations, this construction has no
general validity guarantee under SRSWOR and
is used here exclusively as a diagnostic
benchmark.

Since $0<c_{N,n}\leq1$ and the auxiliary
quantiles are nonnegative,
$I_C^0(x)\subseteq I_C(x)$.
Before deterministic refinement, their lengths
satisfy
\[
\begin{aligned}
|I_C^0(x)|
&=1-Q_\gamma(x)-Q_\gamma(1-x),\\
|I_C(x)|
&=1-c_{N,n}\{Q_\gamma(x)+Q_\gamma(1-x)\}.
\end{aligned}
\]
Combining these expressions yields the identity
\begin{equation}
|I_C(x)|
=
|I_C^0(x)|
+\frac{n-1}{N}\{1-|I_C^0(x)|\}.
\label{eq:correction_cost}
\end{equation}
Thus, the additional length depends only on
the population and sample sizes and the
uncorrected interval length. In particular,
$0\leq|I_C(x)|-|I_C^0(x)|\leq(n-1)/N$.
Writing $W(I)=E_d(|I(Y)|)$ and taking
expectations in \eqref{eq:correction_cost} gives
\[
W(I_C)
=
W(I_C^0)
+\frac{n-1}{N}\{1-W(I_C^0)\}.
\]
Consequently, when the uncorrected expected
length is small, the additional expected length
is close to $(n-1)/N=f(1-1/n)$, which in turn
approaches the sampling fraction as $n$ increases.

Deterministic refinement may attenuate this
effect. Indeed, defining
$I_C^{0,\dagger}(x)=I_C^0(x)\cap I_{\mathrm{det}}(x)$
gives $I_C^{0,\dagger}(x)\subseteq I_C^\dagger(x)$.
Since intersection with a common interval cannot
increase the difference in length between two
nested intervals,
\[
\begin{aligned}
0
&\leq|I_C^\dagger(x)|-|I_C^{0,\dagger}(x)|\\
&\leq\frac{n-1}{N}\{1-|I_C^0(x)|\}.
\end{aligned}
\]
These comparisons concern the original set
intersections, before any replacement of
empty intervals for numerical implementation.

The identity in \eqref{eq:correction_cost} also
characterizes the relative impact of the
correction.
For any sequence of sample configurations
satisfying $|I_C^0(x)|\to0$, with $n\to\infty$,
we have
$\{|I_C(x)|-|I_C^0(x)|\}/f\to1$.
More generally, whenever $|I_C^0(x)|>0$,
\[
\frac{|I_C(x)|}{|I_C^0(x)|}
=
1+\frac{n-1}{N}
\left\{\frac1{|I_C^0(x)|}-1\right\}.
\]
Thus, along sequences of positive uncorrected
lengths tending to zero, with $n\to\infty$,
the relative effect of the correction vanishes
if and only if $f=o(|I_C^0(x)|)$.
For example, if the uncorrected interval length
is asymptotically proportional to $n^{-1/2}$,
this condition becomes $f=o(n^{-1/2})$, or
equivalently $n^{3/2}/N\to0$.
For constant populations, as established in
Section~\ref{sec:constant_sample_configurations},
the corresponding condition is more restrictive:
$f=o(n^{-1})$.

Although a general asymptotic characterization
of the uncorrected spacing interval under
SRSWOR is beyond the scope of the present
analysis, these results identify the sampling
fraction as a key determinant of the relative
efficiency of the proposed procedure.
They also suggest that its main practical
advantage occurs for small samples drawn
from large finite populations.
The following numerical experiments investigate
this phenomenon by comparing the proposed
interval with existing nonasymptotic confidence
intervals.

\section{Numerical experiments}
\label{sec:numerical_experiments}

\subsection{Experimental design and evaluation criteria}
\label{sec:experimental_design}
\label{sec:simulation_criteria}

The preceding theoretical analysis identifies the
sampling fraction as a key determinant of the
relative efficiency of the proposed confidence
interval. We investigate this phenomenon numerically
by comparing its coverage probability and expected
length with those of existing nonasymptotic
confidence intervals across a range of population
configurations and sampling regimes.

For each population size $N$, let
$u_i=(i-1/2)/N$ $(i=1,\ldots,N)$.
We consider the seven deterministic finite
populations described in
Table~\ref{tab:simulation_populations}, where
$F^{-1}_{a,b}$ denotes the quantile function
of a $\operatorname{Beta}(a,b)$ distribution.
These configurations encompass different degrees
of variability, asymmetry and prevalence of
extreme values. The population values remain
fixed throughout each experiment, so that no
superpopulation assumptions are imposed.

\begin{table}[htbp]
\centering
\caption{Finite populations considered in
the numerical experiments.}
\label{tab:simulation_populations}
\begin{tabular}{@{}ll@{\quad}ll@{}}
\hline
Population & $y_i$ &
Population & $y_i$ \\
\hline
Binary (30\%) & $\mathbf1\{u_i>0.70\}$ &
Symmetric beta & $F^{-1}_{2,2}(u_i)$ \\
Binary (1\%) & $\mathbf1\{u_i>0.99\}$ &
Skewed beta & $F^{-1}_{1/2,3}(u_i)$ \\
Rare high values & $0.2+0.8\mathbf1\{u_i>0.99\}$ &
Concentrated beta & $F^{-1}_{30,30}(u_i)$ \\
Constant & $0.5$ & & \\
\hline
\end{tabular}
\end{table}

To investigate separately the effects of sample
size and sampling fraction, we consider
$n\in\{10,30,50,100,500\}$ and
$f\in\{0.001,0.005,0.01,0.05,0.10\}$,
with $N=n/f$.
Combining these 25 sampling configurations
with the seven population types yields
175 experimental scenarios.
For each scenario, we independently generate
$R=5000$ simple random samples without replacement.
All procedures are evaluated on the same samples,
retaining the random order of extraction for
the sequential methods.
The nominal confidence level is $1-\alpha=0.95$.
For the continuous-spacing interval, we use
the Monte Carlo construction of
Section~\ref{sec:monte_carlo_confidence_intervals},
with $B=1999$ and
$r=\lfloor(B+1)\alpha/2\rfloor=50$,
which retains the finite-sample coverage guarantee.

We compare the proposed interval with six general
nonasymptotic competitors.
Three are derived from the concentration
inequalities of \citet{BardenetMaillard2015}:
the Hoeffding--Serfling interval, based on
Corollary~2.5; the Bernstein--Serfling interval,
based on Corollary~3.6; and a refined two-sided
empirical Bernstein--Serfling interval,
obtained from Lemma~4.1 and Corollary~3.6.
The Bernstein--Serfling interval serves as an
oracle benchmark, since it requires knowledge
of the population variance.
The remaining three competitors exploit the
sequential sampling structure: the predictable
Hoeffding and predictable empirical Bernstein
intervals of \citet{WaudbySmithRamdas2020},
based on Theorems~3.1 and~3.2 and their
corresponding corollaries, and the hedged
without-replacement betting interval of
\citet{WaudbySmithRamdas2024}, based on
Theorem~4 and Remark~4.
For these sequential methods, we use the tuning
parameters appropriate for a fixed target sample
size and take the running intersection of the
corresponding confidence sequences.
The precise interval expressions, tuning parameters
and computational details are provided in
Section~\ref{sec:competing_intervals} of the
Supplementary Material.

As additional benchmarks, we consider the usual
normal interval with finite-population correction,
$\overline Y_n\pm z_{1-\alpha/2}
\{(1-f)s_n^2/n\}^{1/2}$, where $z_p$ denotes
the $p$-quantile of the standard normal distribution
and $s_n^2=(n-1)^{-1}\sum_{i=1}^n(Y_i-\overline Y_n)^2$,
and, for binary populations, the exact
hypergeometric interval
\eqref{eq:binary_hypergeometric_interval}.
The former serves as an asymptotic benchmark,
whereas the latter exploits prior knowledge of
the binary population support.
We also include the uncorrected spacing interval
\eqref{eq:uncorrected_continuous_interval}
as a diagnostic benchmark to quantify the
effect of the threshold correction.
The corrected and uncorrected spacing intervals
are evaluated using the same auxiliary Monte Carlo
quantiles.
All procedures are refined by intersection with
$I_{\mathrm{det}}(Y)$, following the conventions
in Section~\ref{sec:bilateral_confidence_intervals}.

For each procedure $I$, we evaluate its coverage
probability
$C(I)=\Pr_{d,\mathrm{MC}}\{\mu_N\in I(Y)\}$
and expected length
$W(I)=E_{d,\mathrm{MC}}(|I(Y)|)$.
For procedures without auxiliary randomization,
these quantities reduce to their counterparts
under the sampling design alone.
The corresponding Monte Carlo estimates are
\begin{align}
\widehat C(I)
&=\frac1R\sum_{k=1}^R
\mathbf1\{\mu_N\in I^{(k)}\},
\label{eq:estimated_coverage}\\
\widehat W(I)
&=\frac1R\sum_{k=1}^R|I^{(k)}|,
\label{eq:estimated_expected_length}
\end{align}
where $I^{(k)}$ is the interval returned in
replication $k$, including auxiliary simulation
whenever required.

\subsection{Coverage and relative expected length}
\label{sec:simulation_results}

Table~\ref{tab:simulation_coverage} summarizes
the empirical coverage probabilities across
the experimental scenarios, assigning equal
weight to each scenario in the calculation
of average coverage.

\begin{table}[htbp]
\centering
\caption{Minimum and average empirical coverage
probabilities (in percentages) across scenarios,
and number of scenarios with coverage below
the nominal level of 95\%.}
\label{tab:simulation_coverage}
\begin{tabular}{lrrr}
\hline
Procedure & Minimum & Average & Below 95\% \\
\hline
Corrected spacing & 95.54 & 99.33 & 0/175 \\
Hedged betting & 96.64 & 99.42 & 0/175 \\
Predictable empirical Bernstein
& 98.28 & 99.91 & 0/175 \\
Predictable Hoeffding & 98.46 & 99.85 & 0/175 \\
Hoeffding--Serfling & 99.58 & 99.97 & 0/175 \\
Bernstein--Serfling (oracle)
& 99.90 & 100.00 & 0/175 \\
Refined empirical Bernstein--Serfling
& 99.98 & 100.00 & 0/175 \\
\hline
Hypergeometric & 95.26 & 97.86 & 0/50 \\
Uncorrected spacing & 95.14 & 98.82 & 0/175 \\
Normal with correction & 8.84 & 80.53 & 140/175 \\
\hline
\end{tabular}
\begin{tabnote}
\raggedright
Coverage percentages are rounded to two decimal
places. The largest estimated Monte Carlo standard
error of a scenario-specific coverage estimate
is 0.70 percentage points.
\end{tabnote}
\end{table}

The proposed interval and all six general
nonasymptotic competitors exhibit empirical
coverage above the nominal level in all
175 scenarios, although the concentration-based
intervals are often substantially conservative.
For the proposed interval, the minimum empirical
coverage of 95.54\% occurs for the binary
population with 30\% ones, $n=500$ and
$f=0.001$, with a Monte Carlo standard error
of approximately 0.29 percentage points.
In contrast, the normal interval exhibits
considerable undercoverage, particularly for
populations containing rare extreme values.
No empirical undercoverage is observed for the
uncorrected spacing interval, although this
does not establish its general validity under
SRSWOR. No empty intersections requiring
replacement by the deterministic interval
were observed for any procedure.

To evaluate relative efficiency, let $\mathcal J$
denote the set of six general nonasymptotic
competitors and write
$\widehat W_\star=\min_{j\in\mathcal J}
\widehat W(I_j^\dagger)$.
For each scenario, we measure the relative
performance of the proposed interval by
\[
\widehat G
=
100\left\{
1-\frac{\widehat W(\widehat I_{C,B}^\dagger)}
{\widehat W_\star}
\right\}.
\]
Positive values of $\widehat G$ indicate that
the proposed interval has a smaller estimated
expected length than every general competitor.
The minimization is performed over estimated
expected lengths rather than over individual
realized interval lengths.

Among the general competitors, the hedged betting
interval achieves the smallest estimated expected
length in 170 of the 175 scenarios, whereas the
predictable Hoeffding interval is best in the
remaining five, all corresponding to the binary
population with 1\% ones and $n=10$.
The proposed interval outperforms every general
competitor in 124 scenarios, with substantial
variation across sampling configurations.

\begin{table}[htbp]
\centering
\caption{Relative performance of the proposed
interval against the six general nonasymptotic
competitors. Each cell reports the number of
favourable population types, out of seven,
and the average percentage reduction in
estimated expected length across all seven
population types (in parentheses).
Negative percentages indicate longer intervals.}
\label{tab:favorable_sampling_regimes}
\small
\begin{tabular}{rccccc}
\hline
& \multicolumn{5}{c}{Sampling fraction $f$} \\
\cline{2-6}
$n$ & 0.001 & 0.005 & 0.01 & 0.05 & 0.10 \\
\hline
10
& 7 (29.5) & 7 (28.9) & 7 (28.2)
& 7 (22.0) & 7 (14.0) \\
30
& 7 (33.5) & 7 (32.1) & 7 (30.2)
& 7 (15.0) & 0 ($-5.0$) \\
50
& 7 (32.6) & 7 (30.2) & 7 (27.3)
& 6 (3.6) & 0 ($-27.4$) \\
100
& 7 (29.7) & 7 (25.5) & 7 (20.3)
& 0 ($-22.7$) & 0 ($-78.8$) \\
500
& 7 (19.3) & 5 (4.0) & 1 ($-15.1$)
& 0 ($-171.5$) & 0 ($-375.6$) \\
\hline
\end{tabular}
\end{table}

As shown in Table~\ref{tab:favorable_sampling_regimes},
the proposed interval outperforms every general
competitor across all population types and
sample sizes when $f=0.001$, and across all
sampling fractions when $n=10$.
More generally, it achieves the smallest
estimated expected length among the general
intervals in all 84 scenarios satisfying
$n\leq100$ and $f\leq0.01$, with reductions
in estimated expected length ranging from
2.15\% to 47.13\%, averaging 28.99\%
and with a median of 33.03\%.
Its relative performance deteriorates, however,
as the sample size and sampling fraction increase,
in agreement with the theoretical analysis
in Section~\ref{sec:cost_of_validity}.

For binary populations, the specialized
hypergeometric interval is shorter than the
proposed interval in all 50 scenarios,
reflecting the advantage of exploiting prior
knowledge of the population support.
The estimated Monte Carlo standard errors of
the individual expected lengths for the proposed
interval and the six general competitors are
all below 0.0017.
The reported comparisons are descriptive and
based on estimated expected lengths; small
differences should therefore be interpreted
in light of Monte Carlo uncertainty.

\subsection{The empirical cost of the threshold correction}
\label{sec:simulation_cost_of_validity}

To assess the empirical magnitude of the cost
characterized by \eqref{eq:correction_cost},
we compare the deterministically refined corrected
and uncorrected continuous-spacing intervals using
the same auxiliary Monte Carlo quantiles.
The uncorrected interval achieves a smaller
estimated expected length than every general
competitor in all 175 scenarios, with an average
reduction of 28.92\% relative to the shortest
competitor in each scenario.
The threshold correction reduces the number
of favourable scenarios from 175 to 124.

The relative cost of the correction is particularly
pronounced for populations with small variability.
For example, for the constant population with
$n=500$ and $f=0.10$, the estimated expected
length increases from approximately $0.0074$
to $0.1064$, compared with $0.0140$ for the
hedged betting interval.
Further numerical results are reported in
Table~\ref{tab:cost_correction_example} of the
Supplementary Material.

These findings agree with the theoretical
analysis in Section~\ref{sec:cost_of_validity}
and suggest that the main limitation arises
from the particular threshold correction,
rather than from the underlying spacing
construction.
Nevertheless, the uncorrected interval has
no general validity guarantee under SRSWOR.

\section{Discussion}
\label{sec:discussion}
Although the proposed confidence intervals require
neither knowledge of the population variance nor
numerical inversion over candidate population means,
their efficiency is constrained by the threshold
correction required to ensure validity under
sampling without replacement.
While the multiplicative correction factor
tends to one as the sampling fraction tends to
zero, its relative effect on interval length
depends on the rate at which the uncorrected
interval shrinks. The analysis of constant populations
illustrates this distinction particularly clearly:
a vanishing sampling fraction alone is insufficient
to preserve the leading term of the original
interval length.

The favourable empirical performance of the
uncorrected spacing interval suggests that
substantial efficiency gains might be possible
through sharper validity corrections.
An important question is whether the stochastic
domination argument developed here can be refined
to account more effectively for the sampling
fraction or the observed sample configuration,
while retaining the finite-sample coverage
guarantee. Likewise, the pointwise inclusion of
the continuous interval in its discrete counterpart,
when constructed from exact auxiliary quantiles,
concerns the particular corrections proposed here
and does not rule out more efficient discrete-spacing
constructions.

Further directions include the asymptotic
characterization of spacing-based intervals under
sampling without replacement and the extension
of the proposed methodology to more general
sampling designs. Extensions to stratified
sampling and inference for functions of
finite-population totals, particularly ratios,
would broaden its applicability to problems
arising in survey sampling.

\section*{Declaration of the use of generative AI
and AI-assisted technologies}
During the preparation of this work, the author
used OpenAI's ChatGPT to assist in the exploration
of mathematical conjectures, the development and
checking of mathematical arguments, the implementation
of computational methods, and the preparation and
revision of the manuscript.
After using this tool, the author reviewed and
edited the content as necessary and takes full
responsibility for the content of the publication.

\section*{Data availability}
\phantomsection
\label{sec:data_availability}
No empirical datasets were used in this study.
The R code for computing the confidence intervals,
reproducing the simulation study and generating
the numerical tables, together with the simulation
results, is available at
\url{https://github.com/carloserwin/finite-population-spacings}.

\section*{Supplementary material}
The Supplementary Material provides detailed
derivations of the competing confidence intervals,
including a refinement of the empirical
Bernstein--Serfling interval, together with
computational details and a comparison of the
computational complexity of the methods.

\bibliographystyle{biometrika}
\bibliography{references}

\clearpage
\section*{Supplementary material}
\appendix

\section{Competing confidence intervals}
\label{sec:competing_intervals}

\subsection{Serfling-type confidence intervals}
\label{sec:serfling_intervals}

We provide a unified derivation of the competing
confidence intervals considered in
Section~\ref{sec:numerical_experiments},
specifying their expressions, tuning parameters
and computational implementation under a common
framework. Throughout this section, we consider
SRSWOR from a fixed population $y_{1:N}\in[0,1]^N$,
with $1\leq n<N$ and nominal confidence level
$1-\alpha$.

Write
$\sigma_N^2=N^{-1}\sum_{i=1}^N(y_i-\mu_N)^2$
for the population variance and
$\widehat\sigma_n^2
=n^{-1}\sum_{i=1}^n(Y_i-\overline Y_n)^2$
for its empirical counterpart.
All intervals are subsequently refined by
intersection with the deterministic interval
$I_{\mathrm{det}}(Y)$ defined in
\eqref{eq:deterministic_confidence_interval}.

The concentration inequalities of
\citet{BardenetMaillard2015} yield a family
of nonasymptotic confidence intervals of the form
$I_j(Y)=[\overline Y_n-r_j,\overline Y_n+r_j]$,
where the radius $r_j$ depends on the particular
concentration inequality employed.
Specializing their results to populations
supported on $[0,1]$, define the correction
quantities
\[
\rho_{N,n}
=
\begin{cases}
1-\dfrac{n-1}{N}, & n\leq N/2,\\[6pt]
(1-f)\left(1+\dfrac1n\right), & n>N/2,
\end{cases}
\]
and
\[
\kappa_{N,n}
=
\begin{cases}
\dfrac43+
\sqrt{\dfrac{n(n-1)}{N(N-n+1)}},
& n\leq N/2,\\[10pt]
\dfrac43+
\sqrt{\dfrac{(N-n-1)(N-n)}{N(n+1)}},
& n>N/2.
\end{cases}
\]
For ease of notation, write $\ell_k=\log(k/\alpha)$.

The simplest construction follows from the
Hoeffding--Serfling inequality in Corollary~2.5
of \citet{BardenetMaillard2015}, which establishes
that, for $0<\delta<1$,
\[
\Pr_d\left\{
\overline Y_n-\mu_N>
\sqrt{\frac{\rho_{N,n}\log(1/\delta)}{2n}}
\right\}
\leq\delta.
\]
Applying the same inequality to the complementary
population $1-y_{1:N}$ and controlling both
tails by a union bound with $\delta=\alpha/2$
yields the Hoeffding--Serfling radius
\begin{equation}
r_{\mathrm{HS}}
=
\sqrt{\frac{\rho_{N,n}\ell_2}{2n}}.
\label{eq:radius_HS}
\end{equation}
Before deterministic refinement, the resulting
interval length depends only on the population
size, sample size and confidence level.

A variance-dependent alternative is obtained
from the Bernstein--Serfling inequality in
Corollary~3.6 of \citet{BardenetMaillard2015}.
Defining
\begin{equation}
b_{N,n}(s,\delta)
=
s\sqrt{\frac{2\rho_{N,n}\log(1/\delta)}{n}}
+
\frac{\kappa_{N,n}\log(1/\delta)}{n},
\label{eq:bs_radius_function}
\end{equation}
the inequality can be written as
$\Pr_d\{\overline Y_n-\mu_N>
b_{N,n}(\sigma_N,\delta)\}\leq2\delta$.
Since the population variance is invariant
under complementation, the two-sided bound is
\begin{equation}
\Pr_d\left\{
|\overline Y_n-\mu_N|>
b_{N,n}(\sigma_N,\delta)
\right\}
\leq4\delta.
\label{eq:bs_two_sided}
\end{equation}
Consequently, taking $\delta=\alpha/4$ gives
the Bernstein--Serfling radius
$r_{\mathrm{BS}}=b_{N,n}(\sigma_N,\alpha/4)$.
As this construction requires knowledge of
$\sigma_N$, we use it as an oracle benchmark
rather than as a directly implementable
procedure under our original assumptions.

To remove the requirement of knowing the
population variance, Theorem~4.3 of
\citet{BardenetMaillard2015} replaces $\sigma_N$
by its empirical counterpart and introduces
an additional correction. Specifically,
\[
\Pr_d\left\{
\overline Y_n-\mu_N>
\widehat\sigma_n
\sqrt{\frac{2\rho_{N,n}\log(1/\delta)}{n}}
+
\kappa_{\mathrm E}\frac{\log(1/\delta)}{n}
\right\}
\leq5\delta,
\]
where $\kappa_{\mathrm E}=7/3+3/\sqrt2$.
Since $\widehat\sigma_n$ is also invariant
under complementation, applying this inequality
to both tails with $\delta=\alpha/10$ gives
the empirical Bernstein--Serfling radius
\begin{equation}
r_{\mathrm{EBS}}
=
\widehat\sigma_n
\sqrt{\frac{2\rho_{N,n}\ell_{10}}{n}}
+
\frac{\kappa_{\mathrm E}\ell_{10}}{n}.
\label{eq:radius_EBS}
\end{equation}
The three constructions above satisfy
$\Pr_d\{\mu_N\in I_j(Y)\}\geq1-\alpha$
for $j\in\{\mathrm{HS},\mathrm{BS},\mathrm{EBS}\}$.

Although the empirical Bernstein--Serfling
interval accounts for unknown population
variability, its direct two-sided construction
controls each tail separately, thereby
accounting twice for the same variance estimation
error. A sharper interval can be obtained
by controlling this error only once.

By Lemma~4.1 of \citet{BardenetMaillard2015},
for $0<\delta_v<1$, the inequality
\[
\sigma_N
\leq\widehat\sigma_n+
(1+\sqrt{1+\rho_{N,n}})
\sqrt{\frac{\log(3/\delta_v)}{2n}}
\]
holds with probability at least $1-\delta_v$.
Moreover, since $y_i^2\leq y_i$
$(i=1,\ldots,N)$, we have
$\sigma_N^2\leq\mu_N(1-\mu_N)\leq1/4$.
Combining these two bounds gives the
upper confidence bound
\begin{equation}
\widetilde\sigma_n(\delta_v)
=
\min\left\{
\frac12,\,
\widehat\sigma_n+
(1+\sqrt{1+\rho_{N,n}})
\sqrt{\frac{\log(3/\delta_v)}{2n}}
\right\},
\label{eq:bm_refined_variance_bound}
\end{equation}
which satisfies
$\Pr_d\{\sigma_N>\widetilde\sigma_n(\delta_v)\}
\leq\delta_v$.
The following proposition combines this
variance bound with the two-sided
Bernstein--Serfling inequality.

\begin{proposition}[Refined two-sided empirical
Bernstein--Serfling interval]
\label{prop:refined_ebs}
Let $\delta_m,\delta_v>0$ satisfy
$4\delta_m+\delta_v\leq\alpha$ and define
\[
r_{\mathrm{EBS}}^\star(\delta_m,\delta_v)
=
b_{N,n}(\widetilde\sigma_n(\delta_v),\delta_m),
\]
where $b_{N,n}$ and $\widetilde\sigma_n$
are defined in \eqref{eq:bs_radius_function}
and \eqref{eq:bm_refined_variance_bound},
respectively.
Then
\[
\Pr_d\left\{
|\overline Y_n-\mu_N|
\leq r_{\mathrm{EBS}}^\star(\delta_m,\delta_v)
\right\}
\geq1-\alpha.
\]
\end{proposition}

\begin{proof}
On the event
$\{\sigma_N\leq\widetilde\sigma_n(\delta_v)\}$,
monotonicity of $b_{N,n}(s,\delta_m)$ in $s$
implies
$b_{N,n}(\sigma_N,\delta_m)
\leq r_{\mathrm{EBS}}^\star(\delta_m,\delta_v)$.
Consequently, by a union bound and
\eqref{eq:bs_two_sided},
\[
\begin{aligned}
&\Pr_d\left\{
|\overline Y_n-\mu_N|>
r_{\mathrm{EBS}}^\star(\delta_m,\delta_v)
\right\}\\
&\quad\leq
\Pr_d\left\{
|\overline Y_n-\mu_N|>
b_{N,n}(\sigma_N,\delta_m)
\right\}
+
\Pr_d\{\sigma_N>\widetilde\sigma_n(\delta_v)\}\\
&\quad\leq4\delta_m+\delta_v
\leq\alpha.
\end{aligned}
\]
\end{proof}

For implementation, we choose $\delta_m=\alpha/7$
and $\delta_v=3\alpha/7$, which satisfy
$4\delta_m+\delta_v=\alpha$ and equalize the
logarithmic terms in the mean and variance
bounds, since
$\log(1/\delta_m)=\log(3/\delta_v)=\ell_7$.
Writing
\begin{equation}
\widetilde\sigma_n
=
\min\left\{
\frac12,\,
\widehat\sigma_n+
(1+\sqrt{1+\rho_{N,n}})
\sqrt{\frac{\ell_7}{2n}}
\right\},
\label{eq:bm_refined_sigma_explicit}
\end{equation}
we obtain the refined radius
\begin{equation}
r_{\mathrm{EBS}}^\star
=
\widetilde\sigma_n
\sqrt{\frac{2\rho_{N,n}\ell_7}{n}}
+
\frac{\kappa_{N,n}\ell_7}{n}.
\label{eq:radius_EBS_refined}
\end{equation}
The resulting interval
$I_{\mathrm{EBS}}^\star(Y)
=[\overline Y_n-r_{\mathrm{EBS}}^\star,\,
\overline Y_n+r_{\mathrm{EBS}}^\star]$
has coverage probability at least $1-\alpha$
by Proposition~\ref{prop:refined_ebs}.
The chosen allocation is convenient rather
than optimal. Other deterministic allocations
satisfying $4\delta_m+\delta_v\leq\alpha$
are possible, whereas choosing the allocation
adaptively from the observed sample would
require additional justification.

\begin{corollary}[Uniform improvement of the empirical
Bernstein--Serfling interval]
\label{cor:comparison_ebs}
For every sample configuration $x_{1:n}\in[0,1]^n$,
$I_{\mathrm{EBS}}^\star(x)\subseteq
I_{\mathrm{EBS}}(x)$.
The same inclusion holds after intersection
with $I_{\mathrm{det}}(x)$.
\end{corollary}

\begin{proof}
Dropping the upper bound $1/2$ in
\eqref{eq:bm_refined_sigma_explicit} and
substituting the resulting inequality into
\eqref{eq:radius_EBS_refined} yields
\[
\begin{aligned}
r_{\mathrm{EBS}}^\star
\leq{}&
\widehat\sigma_n
\sqrt{\frac{2\rho_{N,n}\ell_7}{n}}\\
&+
\left\{
\kappa_{N,n}
+\sqrt{\rho_{N,n}}(1+\sqrt{1+\rho_{N,n}})
\right\}\frac{\ell_7}{n}.
\end{aligned}
\]
Since $0<\rho_{N,n}\leq1$ and
$\kappa_{N,n}\leq4/3+1/\sqrt2$, we have
\[
\begin{aligned}
&\kappa_{N,n}
+\sqrt{\rho_{N,n}}(1+\sqrt{1+\rho_{N,n}})\\
&\qquad\leq
\frac43+\frac1{\sqrt2}+1+\sqrt2
=\kappa_{\mathrm E}.
\end{aligned}
\]
Comparing with \eqref{eq:radius_EBS} and using
$\ell_7<\ell_{10}$ therefore gives
$r_{\mathrm{EBS}}^\star<r_{\mathrm{EBS}}$.
The result follows since both intervals have
the same centre and intersection with a
common set preserves inclusion.
\end{proof}

The refined interval thus improves uniformly
upon the direct two-sided empirical
Bernstein--Serfling construction while
retaining its finite-sample coverage guarantee.
For this reason, we use the refined empirical
Bernstein--Serfling interval in our main
numerical comparisons.

Table~\ref{tab:serfling_interval_radii}
summarizes the radii of the four intervals
for ease of implementation.

\begin{table}[htbp]
\centering
\caption{Radii of Serfling-type confidence intervals
with nominal confidence level $1-\alpha$ for finite
populations supported on $[0,1]$.}
\label{tab:serfling_interval_radii}
\renewcommand{\arraystretch}{1.8}
\begin{tabular}{ll}
\hline
Procedure & Radius $r_j$\\
\hline
Hoeffding--Serfling &
$\displaystyle
\sqrt{\frac{\rho\ell_2}{2n}}$\\

Bernstein--Serfling (oracle) &
$\displaystyle
\sigma_N\sqrt{\frac{2\rho\ell_4}{n}}
+\frac{\kappa\ell_4}{n}$\\

Empirical Bernstein--Serfling &
$\displaystyle
\widehat\sigma_n\sqrt{\frac{2\rho\ell_{10}}{n}}
+\frac{\kappa_{\mathrm E}\ell_{10}}{n}$\\

Refined empirical Bernstein--Serfling &
$\displaystyle
\widetilde\sigma_n\sqrt{\frac{2\rho\ell_7}{n}}
+\frac{\kappa\ell_7}{n}$\\
\hline
\end{tabular}

\begin{tabnote}
\raggedright
Here $\ell_k=\log(k/\alpha)$,
$\rho=\rho_{N,n}$,
$\kappa=\kappa_{N,n}$, and
$\kappa_{\mathrm E}=7/3+3/\sqrt2$.
The quantity $\widetilde\sigma_n$ is defined
in \eqref{eq:bm_refined_sigma_explicit}.
\end{tabnote}
\end{table}

In our implementation, when $n=1$, we use
the Hoeffding--Serfling interval in place
of the Bernstein-type intervals, whereas
when $n=N$, all procedures return the
singleton $\{\overline Y_N\}$.
These conventions are immaterial to the
numerical experiments in
Section~\ref{sec:numerical_experiments},
where $1<n<N$ throughout.

\subsection{Predictable concentration-based
confidence intervals}
\label{sec:wsr_concentration_intervals}
\label{sec:wsr_empirical_bernstein_interval}

The confidence intervals developed by
\citet{WaudbySmithRamdas2020} exploit the
sequential structure of sampling without
replacement through predictable exponential
supermartingales. Unlike the Serfling-type
constructions, these procedures depend on
the order in which the observations are
extracted. If this order is unavailable,
an independent uniform random permutation
of the sample recovers the sequential
sampling model.

Recall from \eqref{eq:conditional_mean_wor}
that
$E_d(Y_t\mid\mathcal F_{t-1})
=(N\mu_N-S_{t-1})/(N-t+1)$.
Defining $a_t=N/(N-t+1)$ and
$b_t=Y_t+S_{t-1}/(N-t+1)$ therefore gives
$E_d(b_t\mid\mathcal F_{t-1})=a_t\mu_N$.
For a positive predictable sequence
$\lambda_{1:n}$, where $\lambda_t$ is
$\mathcal F_{t-1}$-measurable, consider the
weighted mean
\[
\widetilde\mu_t(\lambda_{1:t})
=
\frac{\sum_{i=1}^t\lambda_i b_i}
{\sum_{i=1}^t\lambda_i a_i}.
\]
This is the estimator introduced in
Equation~(3.2) of \citet{WaudbySmithRamdas2020},
expressed in our notation.

Both confidence sequences considered below
have the common form
\begin{equation}
C_t(\lambda_{1:t})
=
[\widetilde\mu_t(\lambda_{1:t})-r_t,\,
 \widetilde\mu_t(\lambda_{1:t})+r_t],
\label{eq:wsr_common_confidence_sequence}
\end{equation}
where
\[
r_t
=
\frac{\ell_2+\sum_{i=1}^t d_i}
{\sum_{i=1}^t\lambda_i a_i},
\qquad
\ell_2=\log(2/\alpha).
\]
The two constructions differ in their choice
of predictable parameters $\lambda_i$ and
penalty terms $d_i$.
For the choices specified below, both satisfy
the simultaneous coverage guarantee
\begin{equation}
\Pr_d\left(
\bigcap_{t=1}^n
\{\mu_N\in C_t(\lambda_{1:t})\}
\right)
\geq1-\alpha.
\label{eq:wsr_simultaneous_coverage}
\end{equation}

The predictable Hoeffding construction follows
from Theorem~3.1 of
\citet{WaudbySmithRamdas2020}, which establishes
that
\[
M_t^{\mathrm H}(m)
=
\exp\left\{
\sum_{i=1}^t
\left[
\lambda_i(b_i-a_i m)-\frac{\lambda_i^2}{8}
\right]
\right\},
\]
initialized at $M_0^{\mathrm H}=1$, is a
nonnegative supermartingale when evaluated
at $m=\mu_N$.
Applying Ville's inequality to this process
and its counterpart for the opposite tail
yields the confidence sequence
\eqref{eq:wsr_common_confidence_sequence}
with penalty terms $d_i=\lambda_i^2/8$.

For a fixed target sample size $n$, a convenient
choice is the constant sequence $\lambda_i=\lambda$
$(i=1,\ldots,n)$.
The centre and radius then become
\[
\widetilde\mu_{\mathrm{WH},t}
=
\frac{\sum_{i=1}^t b_i}{\sum_{i=1}^t a_i},
\qquad
r_{\mathrm{WH},t}(\lambda)
=
\frac{\ell_2+t\lambda^2/8}
{\lambda\sum_{i=1}^t a_i}.
\]
Minimizing the radius at time $n$ amounts
to minimizing $\ell_2/\lambda+n\lambda/8$,
which gives $\lambda_{\mathrm H}
=\sqrt{8\ell_2/n}$, corresponding to
Equation~(3.6) of \citet{WaudbySmithRamdas2020}.
Using this value throughout the sequence,
we obtain
\[
r_{\mathrm{WH},t}
=
\frac{\ell_2+t\lambda_{\mathrm H}^2/8}
{\lambda_{\mathrm H}\sum_{i=1}^t a_i}
\quad (t=1,\ldots,n).
\]
In particular, writing
$A_{N,n}=\sum_{i=1}^n(i-1)/(N-i+1)$,
we have $\sum_{i=1}^n a_i=n+A_{N,n}$.
The radius at the target sample size is
therefore
\begin{equation}
r_{\mathrm{WH},n}
=
\frac{\sqrt{n\ell_2/2}}{n+A_{N,n}}.
\label{eq:radius_WH}
\end{equation}
Evaluating the confidence sequence at $t=n$
recovers the fixed-sample interval in
Corollary~3.1 of \citet{WaudbySmithRamdas2020}.

As with the Hoeffding--Serfling interval,
the length of the predictable Hoeffding
interval before refinement is deterministic,
although its centre depends on the observed
sample and its order of extraction.
Combining \eqref{eq:radius_HS} and
\eqref{eq:radius_WH} gives
\[
\frac{|I_{\mathrm{WH}}(Y)|}
{|I_{\mathrm{HS}}(Y)|}
=
\frac{1}{\sqrt{\rho_{N,n}}(1+A_{N,n}/n)}.
\]
Thus, before either deterministic refinement
or running intersection, the relative length
of these two Hoeffding-type intervals depends
exclusively on $N$ and $n$.
After refinement, their relative lengths may
also depend on the observed sample.

To adapt the interval length to unknown
population variability,
\citet{WaudbySmithRamdas2020} develop a
predictable empirical Bernstein construction.
For $t=1,\ldots,n$, let $\overline Y_t=S_t/t$,
initialize the sequential mean predictor
at $\overline Y_0=1/2$, and define the
regularized sequential variability estimate
\begin{equation}
\widehat v_t
=
\frac{\frac14+
\sum_{i=1}^t(Y_i-\overline Y_i)^2}{t+1},
\qquad
\widehat v_0=\frac14.
\label{eq:wsr_predictable_variance}
\end{equation}
Unlike the usual empirical variance, this
quantity incorporates a regularization term
and uses the sequence of sample means.
For the fixed target sample size $n$,
we use the predictable parameters
\[
\lambda_t^{\mathrm E}
=
\min\left\{
\frac12,\,
\sqrt{\frac{2\ell_2}{n\widehat v_{t-1}}}
\right\}
\quad (t=1,\ldots,n),
\]
as proposed in Equation~(3.14) of
\citet{WaudbySmithRamdas2020}, specialized
to observations supported on $[0,1]$.

Writing $\psi_{\mathrm E}(\lambda)
=-\log(1-\lambda)-\lambda$ for
$0\leq\lambda<1$, the supermartingale construction
underlying Theorem~3.2 of
\citet{WaudbySmithRamdas2020}, using the sample
mean predictor of their Corollary~3.2, takes
the form
\[
M_t^{\mathrm E}(m)
=
\exp\left\{
\sum_{i=1}^t
\left[
\lambda_i^{\mathrm E}(b_i-a_i m)
-
(Y_i-\overline Y_{i-1})^2
\psi_{\mathrm E}(\lambda_i^{\mathrm E})
\right]
\right\},
\]
with $M_0^{\mathrm E}=1$.
This is a nonnegative supermartingale at
$m=\mu_N$.
Since both $\widehat v_t$ and
$(Y_t-\overline Y_{t-1})^2$ are invariant
under complementation, the corresponding
opposite-tail construction uses the same
predictable parameters and penalty terms.
Consequently, the empirical Bernstein
confidence sequence has centre
\[
\widetilde\mu_{\mathrm{WE},t}
=
\frac{\sum_{i=1}^t\lambda_i^{\mathrm E}b_i}
{\sum_{i=1}^t\lambda_i^{\mathrm E}a_i}
\]
and radius
\[
r_{\mathrm{WE},t}
=
\frac{
\ell_2+
\sum_{i=1}^t
(Y_i-\overline Y_{i-1})^2
\psi_{\mathrm E}(\lambda_i^{\mathrm E})
}{
\sum_{i=1}^t\lambda_i^{\mathrm E}a_i
}.
\]
Evaluating the resulting confidence sequence
at $t=n$ recovers Corollary~3.2 of
\citet{WaudbySmithRamdas2020}.
In contrast to the predictable Hoeffding
construction, both the centre and radius
of this interval depend on the observed sample,
without requiring knowledge of the population
variance.

The components distinguishing the two
confidence sequences are summarized in
Table~\ref{tab:wsr_tuning_parameters}.

\begin{table}[htbp]
\centering
\caption{Predictable tuning parameters and
penalty terms for the confidence sequences
of \citet{WaudbySmithRamdas2020}.}
\label{tab:wsr_tuning_parameters}
\renewcommand{\arraystretch}{2}
\begin{tabular}{lcc}
\hline
Component & Predictable Hoeffding
& Predictable empirical Bernstein \\
\hline
$\lambda_t$
&
$\displaystyle
\sqrt{\frac{8\ell_2}{n}}$
&
$\displaystyle
\min\left\{
\frac12,
\sqrt{\frac{2\ell_2}{n\widehat v_{t-1}}}
\right\}$
\\

$d_t$
&
$\displaystyle\frac{\lambda_t^2}{8}$
&
$(Y_t-\overline Y_{t-1})^2
\psi_{\mathrm E}(\lambda_t)$
\\
\hline
\end{tabular}

\begin{tabnote}
\raggedright
Here $\ell_2=\log(2/\alpha)$,
$\widehat v_t$ is defined in
\eqref{eq:wsr_predictable_variance},
and $\psi_{\mathrm E}(\lambda)
=-\log(1-\lambda)-\lambda$.
\end{tabnote}
\end{table}

For $j\in\{\mathrm{WH},\mathrm{WE}\}$, write
$C_{j,t}(Y)
=[\widetilde\mu_{j,t}-r_{j,t},
\widetilde\mu_{j,t}+r_{j,t}]$.
Although fixed-sample intervals can be obtained
by taking $I_j(Y)=C_{j,n}(Y)$, the simultaneous
coverage guarantee
\eqref{eq:wsr_simultaneous_coverage}
allows a refinement through the running
intersection
\[
\begin{aligned}
I_j^{\mathrm{RI}}(Y)
&=\bigcap_{t=1}^n C_{j,t}(Y)\\
&=
\left[
\begin{aligned}
&\max_{1\leq t\leq n}
\{\widetilde\mu_{j,t}-r_{j,t}\},\\
&\min_{1\leq t\leq n}
\{\widetilde\mu_{j,t}+r_{j,t}\}
\end{aligned}
\right].
\end{aligned}
\]
By construction,
$\Pr_d\{\mu_N\in I_j^{\mathrm{RI}}(Y)\}
\geq1-\alpha$ and
$I_j^{\mathrm{RI}}(Y)\subseteq I_j(Y)$.
Thus, the refinement preserves the coverage
guarantee and cannot increase the interval
length.

Importantly, the target sample size $n$ remains
fixed in the tuning parameters throughout
the construction; the parameters are not
reoptimized separately at intermediate
times $t$.
The intervals used in our numerical comparisons
are
$I_j^{\mathrm{RI},\dagger}(Y)
=I_j^{\mathrm{RI}}(Y)\cap I_{\mathrm{det}}(Y)$
$(j\in\{\mathrm{WH},\mathrm{WE}\})$.
If this intersection is empty, we report
$I_{\mathrm{det}}(Y)$ instead, following the
convention in
Section~\ref{sec:bilateral_confidence_intervals}.
Such a replacement cannot decrease coverage,
although it may affect the pointwise comparison
of interval lengths.

For computational purposes, define the cumulative
quantities $P_t=\sum_{i=1}^t\lambda_i b_i$,
$Q_t=\sum_{i=1}^t\lambda_i a_i$ and
$J_t=\sum_{i=1}^t d_i$.
The centre and radius of either confidence
sequence are then obtained as
$\widetilde\mu_t=P_t/Q_t$ and
$r_t=(\ell_2+J_t)/Q_t$.
All cumulative quantities can be updated
recursively, as can the running intersection
by retaining the largest lower endpoint and
the smallest upper endpoint encountered
so far. Consequently, both procedures can
be implemented in a single pass through
the sample, with $O(n)$ arithmetic complexity
and without numerical optimization or root
finding.

\subsection{Betting-based confidence intervals}
\label{sec:betting_intervals}
\label{sec:betting_endpoint_computation}

Unlike the preceding concentration-based
procedures, the betting-based interval of
\citet{WaudbySmithRamdas2024} relies on
multiplicative capital processes whose
inversion yields a confidence sequence.
For a candidate population mean $0\leq m\leq1$,
define the corresponding remaining population
mean at time $t$ by
\[
m_t(m)=\frac{Nm-S_{t-1}}{N-t+1}
\quad (t=1,\ldots,n).
\]
By \eqref{eq:conditional_mean_wor},
$E_d(Y_t\mid\mathcal F_{t-1})
=m_t(\mu_N)$.
Thus, under the hypothesis $\mu_N=m$,
the conditional expectation of $Y_t-m_t(m)$
is zero.

Consider nonnegative predictable betting
fractions $\lambda_t^+(m)$ and $\lambda_t^-(m)$
satisfying $\lambda_t^+(m)<1/m_t(m)$ and
$\lambda_t^-(m)<1/\{1-m_t(m)\}$ whenever
$0\leq m_t(m)\leq1$, with ratios having zero
denominator interpreted as $+\infty$.
The corresponding directional capital
processes are
\[
\begin{aligned}
K_t^+(m)
&=\prod_{i=1}^t
[1+\lambda_i^+(m)(Y_i-m_i(m))],\\
K_t^-(m)
&=\prod_{i=1}^t
[1-\lambda_i^-(m)(Y_i-m_i(m))],
\end{aligned}
\]
with $K_0^+(m)=K_0^-(m)=1$.
When evaluated at $m=\mu_N$, both are
nonnegative martingales with respect to
the sampling filtration, since predictability
and the conditional mean identity imply
\[
E_d\left[
1\pm\lambda_t^\pm(\mu_N)
(Y_t-m_t(\mu_N))
\mid\mathcal F_{t-1}
\right]=1.
\]

Following \citet{WaudbySmithRamdas2024},
the two directional processes are combined
through the hedged capital process
$K_t^\pm(m)=
\max\{\omega K_t^+(m),(1-\omega)K_t^-(m)\}$,
where $0<\omega<1$ determines the allocation
of initial capital between the two directions.
We use the symmetric allocation $\omega=1/2$,
so that $K_t^\pm(m)
=\frac12\max\{K_t^+(m),K_t^-(m)\}$.
Although this process is not necessarily
a martingale, it is dominated by
$\frac12 K_t^+(m)+\frac12 K_t^-(m)$,
which, at $m=\mu_N$, is a nonnegative
martingale starting at one.
Consequently, Ville's inequality gives
\begin{equation}
\Pr_d\left\{
\max_{1\leq t\leq n}K_t^\pm(\mu_N)
\geq1/\alpha
\right\}
\leq\alpha.
\label{eq:betting_ville_bound}
\end{equation}

The betting strategy used in our numerical
experiments is based on the regularized
sequential estimates in Equation~(26) of
\citet{WaudbySmithRamdas2024},
\[
\breve\mu_t=\frac{\frac12+S_t}{t+1},
\qquad
\breve v_t=
\frac{\frac14+\sum_{i=1}^t
(Y_i-\breve\mu_i)^2}{t+1},
\]
initialized at $\breve\mu_0=1/2$ and
$\breve v_0=1/4$.
In contrast to the sequential mean predictor
used in Section~\ref{sec:wsr_empirical_bernstein_interval},
$\breve\mu_t$ incorporates a pseudo-observation
equal to $1/2$.
For a fixed target sample size $n$, we use
the untruncated predictable sequence
\[
\lambda_t^{\mathrm B}
=
\sqrt{\frac{2\log(2/\alpha)}
{n\breve v_{t-1}}}
\quad (t=1,\ldots,n),
\]
as recommended in Remark~4 of
\citet{WaudbySmithRamdas2024}.

Given a truncation constant $0<c_{\mathrm B}<1$,
the directional betting fractions are
\[
\begin{aligned}
\lambda_t^+(m)
&=\min\left\{\lambda_t^{\mathrm B},
\frac{c_{\mathrm B}}{m_t(m)}\right\},\\
\lambda_t^-(m)
&=\min\left\{\lambda_t^{\mathrm B},
\frac{c_{\mathrm B}}{1-m_t(m)}\right\},
\end{aligned}
\]
where we take $c_{\mathrm B}=1/2$ throughout
the numerical experiments.
The untruncated sequence is independent of
the candidate mean $m$, which enters only
through the truncations.
Moreover, whenever $0\leq m_t(m)\leq1$, the
corresponding capital factors satisfy
\begin{equation}
1\pm\lambda_t^\pm(m)(Y_t-m_t(m))
\geq1-c_{\mathrm B}>0.
\label{eq:betting_factor_positivity}
\end{equation}
This property facilitates numerical evaluation
of the capital processes on the logarithmic
scale.

By Theorem~4 and Remark~4 of
\citet{WaudbySmithRamdas2024}, inversion of
the hedged capital process, combined with
running intersection, yields a fixed-sample
confidence set.
Since we also apply deterministic refinement,
and to avoid the evaluation of capital processes
at inadmissible remaining means
\citep[Remark~5]{WaudbySmithRamdas2024},
we restrict the inversion directly to
$I_{\mathrm{det}}(Y)=[L_0,U_0]$, where
$L_0=S_n/N$ and $U_0=(S_n+N-n)/N$.
For any $L_0\leq m\leq U_0$ and $t\leq n$,
\[
\begin{aligned}
0\leq S_n-S_{t-1}
&\leq Nm-S_{t-1}\\
&\leq S_n-S_{t-1}+N-n\\
&\leq N-t+1.
\end{aligned}
\]
Hence, every candidate remaining mean
satisfies $0\leq m_t(m)\leq1$ throughout
the inversion.
The deterministically refined confidence
set is
\[
I_{\mathrm B}^\dagger(Y)
=
\left\{
m\in I_{\mathrm{det}}(Y):
\max_{1\leq t\leq n}K_t^\pm(m)<1/\alpha
\right\}.
\]
Since $\mu_N\in I_{\mathrm{det}}(Y)$ almost
surely, \eqref{eq:betting_ville_bound} implies
$\Pr_d\{\mu_N\in I_{\mathrm B}^\dagger(Y)\}
\geq1-\alpha$.

For numerical stability, introduce the
cumulative directional log-capital processes
\[
\begin{aligned}
\ell_t^+(m)
&=\sum_{i=1}^t
\log[1+\lambda_i^+(m)(Y_i-m_i(m))],\\
\ell_t^-(m)
&=\sum_{i=1}^t
\log[1-\lambda_i^-(m)(Y_i-m_i(m))],
\end{aligned}
\]
and let
$H_n^\pm(m)=\max_{1\leq t\leq n}\ell_t^\pm(m)$,
where the superscript indicates either
direction.
Writing $\eta_\alpha=\log(2/\alpha)$,
the confidence set can equivalently be
expressed as
\begin{equation}
I_{\mathrm B}^\dagger(Y)
=
\{m\in[L_0,U_0]:
H_n^+(m)<\eta_\alpha,\,
H_n^-(m)<\eta_\alpha\}.
\label{eq:betting_log_interval}
\end{equation}
This representation avoids numerical evaluation
of potentially very large or very small
products and reduces the problem to inversion
of two directional log-capital functions.

Although these functions involve betting
fractions that depend on the candidate
mean, the following proposition establishes
the monotonicity required for a simple
numerical inversion.

\begin{proposition}[Monotonicity of the capital processes]
\label{prop:betting_monotonicity}
For every fixed sample in its extraction order,
$H_n^+(m)$ is continuous and nonincreasing on
$I_{\mathrm{det}}(Y)$, whereas $H_n^-(m)$
is continuous and nondecreasing.
\end{proposition}

\begin{proof}
For each $i$, the remaining mean $m_i(m)$
is an increasing affine function of $m$.
Fix $i$ and write $q=m_i(m)$,
$a=\lambda_i^{\mathrm B}>0$,
$c=c_{\mathrm B}$, with $0<c<1$, and $y=Y_i$.
The positive capital factor can be expressed
as
\[
\begin{aligned}
g^+(q)
&=1+\min\{a,c/q\}(y-q)\\
&=
\begin{cases}
1+a(y-q), & aq\leq c,\\
1-c+cy/q, & aq>c.
\end{cases}
\end{aligned}
\]
Both branches are nonincreasing in $q$
and agree at the transition point $aq=c$.
Thus, $g^+$ is continuous and nonincreasing
on $[0,1]$.
Similarly, the negative capital factor is
\[
\begin{aligned}
g^-(q)
&=1+\min\{a,c/(1-q)\}(q-y)\\
&=
\begin{cases}
1+a(q-y), & a(1-q)\leq c,\\
1-c+c(1-y)/(1-q), & a(1-q)>c.
\end{cases}
\end{aligned}
\]
Both branches are nondecreasing in $q$
and agree at $a(1-q)=c$.
Hence, $g^-$ is continuous and nondecreasing
on $[0,1]$.
By \eqref{eq:betting_factor_positivity},
all factors are strictly positive, so taking
logarithms, cumulative sums and finite maxima
preserves continuity and the corresponding
monotonicity.
\end{proof}

It follows from Proposition~\ref{prop:betting_monotonicity}
that the directional acceptance sets
\[
\begin{aligned}
\mathcal A^+(Y)
&=\{m\in[L_0,U_0]:H_n^+(m)<\eta_\alpha\},\\
\mathcal A^-(Y)
&=\{m\in[L_0,U_0]:H_n^-(m)<\eta_\alpha\}
\end{aligned}
\]
are intervals extending towards the upper
and lower boundaries of $I_{\mathrm{det}}(Y)$,
respectively, whenever they are nonempty.
By \eqref{eq:betting_log_interval},
$I_{\mathrm B}^\dagger(Y)
=\mathcal A^+(Y)\cap\mathcal A^-(Y)$.
When this intersection is nonempty, its
endpoints are
$L_{\mathrm B}(Y)=\inf\mathcal A^+(Y)$
and $U_{\mathrm B}(Y)=\sup\mathcal A^-(Y)$,
so that
\[
\operatorname{cl}\{I_{\mathrm B}^\dagger(Y)\}
=
[L_{\mathrm B}(Y),U_{\mathrm B}(Y)].
\]
Reporting the closure does not change the
interval length and cannot decrease coverage.

Continuity and monotonicity allow both
endpoints to be computed by one-dimensional
bisection. For the lower endpoint,
if $H_n^+(L_0)<\eta_\alpha$, we set
$L_{\mathrm B}(Y)=L_0$.
Otherwise, if $H_n^+(U_0)\geq\eta_\alpha$,
the positive acceptance set is empty.
In the remaining cases, initialize
$(l,u)=(L_0,U_0)$, which satisfies
$H_n^+(l)\geq\eta_\alpha$ and
$H_n^+(u)<\eta_\alpha$.
For the midpoint $v=(l+u)/2$, update
\[
(l,u)\leftarrow
\begin{cases}
(v,u), & H_n^+(v)\geq\eta_\alpha,\\
(l,v), & H_n^+(v)<\eta_\alpha.
\end{cases}
\]
The procedure is repeated until
$u-l\leq\varepsilon$, where $\varepsilon>0$
is a prescribed numerical tolerance,
and the lower bracket endpoint $l$ is
returned.

The upper endpoint is obtained analogously.
If $H_n^-(U_0)<\eta_\alpha$, we set
$U_{\mathrm B}(Y)=U_0$.
Otherwise, if $H_n^-(L_0)\geq\eta_\alpha$,
the negative acceptance set is empty.
In the remaining cases, initialize
$(l,u)=(L_0,U_0)$, satisfying
$H_n^-(l)<\eta_\alpha$ and
$H_n^-(u)\geq\eta_\alpha$, and update
\[
(l,u)\leftarrow
\begin{cases}
(v,u), & H_n^-(v)<\eta_\alpha,\\
(l,v), & H_n^-(v)\geq\eta_\alpha.
\end{cases}
\]
The procedure is repeated until
$u-l\leq\varepsilon$, and the upper
bracket endpoint $u$ is returned.

Importantly, the numerical endpoints are
chosen as the outward boundaries of the
final bisection brackets.
Consequently, in exact arithmetic, whenever
the original confidence set is nonempty,
the numerical interval
$\widetilde I_{\mathrm B,\varepsilon}^\dagger(Y)$
satisfies
\[
I_{\mathrm B}^\dagger(Y)
\subseteq
\widetilde I_{\mathrm B,\varepsilon}^\dagger(Y)
\subseteq I_{\mathrm{det}}(Y),
\]
with
\[
0\leq
|\widetilde I_{\mathrm B,\varepsilon}^\dagger(Y)|
-|I_{\mathrm B}^\dagger(Y)|
\leq2\varepsilon.
\]
Thus, the numerical inversion is conservative
with respect to the prescribed bisection error.
We use $\varepsilon=10^{-10}$ throughout
our experiments.
If either directional acceptance set is empty,
or if the computed lower endpoint exceeds
the computed upper endpoint, we report
$I_{\mathrm{det}}(Y)$ instead, following
the convention adopted for the other
competing procedures.

\begin{table}[htbp]
\centering
\caption{Specification of the hedged betting
confidence interval used in the numerical
experiments.}
\label{tab:betting_specification}
\renewcommand{\arraystretch}{1.3}
\begin{tabular}{ll}
\hline
Component & Specification \\
\hline
Initial mean estimate & $\breve\mu_0=1/2$\\
Initial variance estimate & $\breve v_0=1/4$\\
Capital allocation & $\omega=1/2$\\
Truncation constant & $c_{\mathrm B}=1/2$\\
Untruncated betting fraction &
$\sqrt{2\log(2/\alpha)/(n\breve v_{t-1})}$\\
Log-capital threshold & $\log(2/\alpha)$\\
Time refinement & Running intersection\\
Inversion domain & $I_{\mathrm{det}}(Y)$\\
Bisection tolerance & $\varepsilon=10^{-10}$\\
\hline
\end{tabular}
\end{table}

The resulting procedure, summarized in
Table~\ref{tab:betting_specification},
corresponds to the hedged without-replacement
confidence interval of
\citet{WaudbySmithRamdas2024}, combined with
deterministic refinement and conservative
numerical inversion.
For implementation, the quantities
$S_{t-1}$, $\breve v_{t-1}$ and
$\lambda_t^{\mathrm B}$ are computed once
before inversion, and the logarithms of
the capital factors are evaluated using
the numerically stable implementation
of $\log(1+x)$, namely \texttt{log1p} in
\texttt{R}.
Each evaluation of either directional
log-capital function requires $O(n)$
arithmetic operations.
Since each bisection iteration halves
the bracket length, at most
\[
\max\left\{
0,\left\lceil
\log_2\left(\frac{1-f}{\varepsilon}\right)
\right\rceil
\right\}
\]
iterations are required for each endpoint,
apart from the initial boundary evaluations.
The overall arithmetic complexity is
therefore $O(n\{1+\log(1/\varepsilon)\})$,
without requiring evaluation of the
capital process on a fine grid of candidate
population means.

\subsection{Simulation protocol and computational considerations}
\label{sec:simulation_protocol}
\label{sec:computational_considerations}

For each experimental scenario, the finite
population is constructed only once, and its
mean and variance are computed before sampling.
All procedures are evaluated on the same
independently drawn samples, thereby providing
a paired experimental design. In each replication,
we draw a simple random sample without replacement,
retaining its extraction order, and compute
the deterministic bounds defining
$I_{\mathrm{det}}(Y)$.

The corrected and uncorrected continuous-spacing
intervals are constructed using the same
auxiliary Monte Carlo quantiles, so that their
comparison isolates the effect of the threshold
correction. All competing intervals are evaluated
on the same observed sample and subsequently
subjected to deterministic refinement, using
the convention for empty intersections described
in Section~\ref{sec:bilateral_confidence_intervals}.
For each procedure, we record the coverage
indicator, the interval length and whether
the deterministic interval was used as a
fallback. Scenario-level results are obtained
by aggregating these quantities over the
$R$ replications.

The hypergeometric interval is evaluated only
when the population is known to be binary,
rather than whenever the observed sample
happens to contain only zeros and ones.
Similarly, knowledge of the population
variance is supplied only to the oracle
Bernstein--Serfling procedure.
For the continuous-spacing construction,
the Monte Carlo quantile rule is used throughout
all scenarios, including binary and constant
sample configurations. In these particular
configurations, we simulate the required
auxiliary order statistic directly using
\eqref{eq:direct_mc_order_statistic},
which preserves its conditional marginal
distribution while reducing computational cost.

To quantify simulation uncertainty, let
$Z_{I,k}=\mathbf1\{\mu_N\in I^{(k)}\}$ and
$D_{I,k}=|I^{(k)}|$ denote the coverage
indicator and interval length for procedure
$I$ in replication $k$.
The Monte Carlo standard errors associated
with \eqref{eq:estimated_coverage} and
\eqref{eq:estimated_expected_length}
are estimated by
\[
\begin{aligned}
\widehat{\operatorname{MCSE}}\{\widehat C(I)\}
&=
\sqrt{\frac{\widehat C(I)
\{1-\widehat C(I)\}}{R}},\\
\widehat{\operatorname{MCSE}}\{\widehat W(I)\}
&=\frac{s_{D,I}}{\sqrt R},
\end{aligned}
\]
where $s_{D,I}$ denotes the sample standard
deviation of $D_{I,1},\ldots,D_{I,R}$.
When the empirical coverage equals one, the
estimated Monte Carlo standard error is zero.
This indicates only that no coverage failures
were observed, rather than that the true coverage
probability is necessarily one.

Coverage indicators are evaluated using an
absolute numerical tolerance of $10^{-14}$ in
the endpoint comparisons.
We additionally record the median and the
90th percentile of the interval lengths,
together with the proportion of replications
requiring replacement by the deterministic
interval.
The complete experiment comprises
$175\times5000=875{,}000$ independently drawn
sample configurations across scenarios.
The resulting scenario-level summaries contain
1625 records, corresponding to nine procedures
evaluated across all 175 scenarios and the
hypergeometric interval evaluated in the
50 binary-population scenarios.

In addition to their statistical properties,
the intervals differ in the computational
effort required for their evaluation.
The Serfling-type intervals admit explicit
expressions involving the sample mean and
empirical variance, or the known population
variance in the oracle construction.
Their evaluation requires $O(n)$ arithmetic
operations, including the calculation of
the necessary sample summaries.
The predictable Hoeffding and empirical
Bernstein intervals also require $O(n)$
operations, since their centres, radii and
running intersections can be evaluated
recursively in a single pass through the
sample.
The hedged betting interval, in contrast,
requires numerical inversion of two directional
log-capital functions. As established in
Section~\ref{sec:betting_endpoint_computation},
the bisection-based implementation has overall
complexity $O(n\{1+\log(1/\varepsilon)\})$,
where $\varepsilon$ is the prescribed
numerical tolerance.

For the continuous-spacing interval, the general
Monte Carlo implementation involves sorting
the observed sample, generating $B$ auxiliary
realizations of the weighted means associated
with $Y$ and $1-Y$, and selecting the required
auxiliary order statistics.
Comparison-based sorting requires $O(n\log n)$
operations, whereas generating exponential
weights and evaluating the corresponding
weighted means requires $O(Bn)$ operations.
The same exponential weights are used for
both endpoints.
Denoting the computational cost of selecting
the required order statistic among $B$
values by $T_{\mathrm{sel}}(B)$, the overall
complexity is
\[
O\{n\log n+Bn+T_{\mathrm{sel}}(B)\}.
\]
With a linear-time selection algorithm, this
reduces to $O(n\log n+Bn)$, whereas fully
sorting the auxiliary values gives a complexity
of at most $O(n\log n+Bn+B\log B)$.
Unlike the betting construction, however,
the spacing interval requires no numerical
inversion over candidate population means:
the auxiliary distributions depend only on
the observed sample, and the threshold
correction is subsequently applied to
their estimated quantiles.

The auxiliary exponential variables need
not be generated simultaneously.
Processing the $B$ auxiliary realizations
in blocks of size $b$ and retaining only
the resulting weighted means reduces the
auxiliary storage requirements from $O(Bn)$
to $O(bn+B)$.
Our implementation uses blocks of size $b=128$.

Further simplifications are available for
binary and constant sample configurations.
As described in
Section~\ref{sec:monte_carlo_confidence_intervals},
the required auxiliary order statistics
can be generated directly using beta
random variables and the corresponding
auxiliary quantile functions.
Apart from evaluating a fixed number of beta
quantile functions, the continuous interval
can then be computed from simple sample
summaries, without sorting the sample or
explicitly generating $B$ weighted means.
At a fixed numerical precision, this permits
an $O(n)$ implementation when these configurations
are identified before sorting.
Our current implementation identifies them
after sorting, but nevertheless avoids the
$O(Bn)$ auxiliary simulation cost.

\begin{table}[htbp]
\centering
\caption{Arithmetic complexity per observed
sample for the main confidence interval
constructions.}
\label{tab:computational_complexity}
\renewcommand{\arraystretch}{1.3}
\begin{tabular}{lll}
\hline
Procedure & Strategy & Complexity\\
\hline
Hoeffding--Serfling & Explicit expression & $O(n)$\\
Bernstein--Serfling (oracle)
& Explicit expression & $O(n)$\\
Refined empirical Bernstein--Serfling
& Explicit expression & $O(n)$\\
Predictable Hoeffding
& Cumulative sums & $O(n)$\\
Predictable empirical Bernstein
& Cumulative sums & $O(n)$\\
Hedged betting & Numerical inversion &
$O(n\{1+\log(1/\varepsilon)\})$\\
Continuous spacing & Auxiliary simulation &
$O(n\log n+Bn)$\\
\hline
\end{tabular}

\begin{tabnote}
\raggedright
The complexity of the continuous-spacing
interval assumes linear-time order statistic
selection and refers to general sample
configurations.
The oracle Bernstein--Serfling complexity assumes
that the population variance is already available.
Population construction and sample generation
are excluded from the comparison.
\end{tabnote}
\end{table}

As summarized in
Table~\ref{tab:computational_complexity},
the concentration-based intervals require only
linear computational effort in the sample size,
whereas the betting and spacing constructions
involve the additional computational parameters
$\varepsilon$ and $B$, respectively.
These parameters play different roles:
reducing $\varepsilon$ improves the numerical
approximation to the betting interval endpoints,
while increasing $B$ improves the resolution
of the auxiliary quantile approximation.
The coverage guarantee holds for every admissible
value of $B$.
The complexity comparison characterizes the
computational structure of the different
methods rather than their actual execution
times, which depend on the implementation,
hardware, numerical precision and observed
sample configuration.

\section{Additional numerical details and results}
\label{sec:additional_numerical_results}

\subsection{Exact assessment for binary populations}
\label{sec:additional_binary_results}

Using the exact expressions for coverage probability
and expected length derived in
Section~\ref{sec:binary_population_example},
we evaluate the continuous-spacing, discrete-spacing
and hypergeometric intervals for binary populations
with $\mu_N=0.3$ and nominal confidence level
$95\%$.
All intervals are intersected with the deterministic
interval before evaluation.

\begin{table}[htbp]
\centering
\caption{Exact coverage probabilities and expected
lengths for binary populations with $\mu_N=0.3$
and nominal confidence level $95\%$, after
deterministic refinement}
\label{tab:binary_exact_assessment}
\begin{tabular}{rrlrrr}
\hline
$N$ & $n$ & Quantity
& Continuous spacing
& Discrete spacing
& Hypergeometric\\
\hline
100 & 10
& Coverage & 0.992686 & 0.999124 & 0.969769\\
& & Expected length & 0.6000 & 0.6815 & 0.5309\\
1000 & 50
& Coverage & 0.987510 & 0.996115 & 0.961759\\
& & Expected length & 0.3007 & 0.3578 & 0.2578\\
1000 & 100
& Coverage & 0.998729 & 0.999984 & 0.961231\\
& & Expected length & 0.2670 & 0.3765 & 0.1766\\
\hline
\end{tabular}
\end{table}

The results in Table~\ref{tab:binary_exact_assessment}
illustrate the conservativeness of the proposed
corrections and the shorter expected lengths of
the continuous-spacing interval relative to its
discrete counterpart.
The hypergeometric interval achieves shorter
expected lengths in all three configurations
by exploiting additional knowledge of the
population support. The proposed spacing-based
intervals, by contrast, are valid over the
entire class of finite populations supported
on $[0,1]$.

\subsection{Additional results on the cost of the correction}
\label{sec:additional_cost_results}

To complement the analysis in
Section~\ref{sec:simulation_cost_of_validity},
we examine the largest sample size and sampling
fraction considered in the numerical experiments.
Table~\ref{tab:cost_correction_example} reports
the estimated expected lengths of the corrected
and uncorrected continuous-spacing intervals,
together with those of the hedged betting interval,
for all seven population configurations.
The two spacing intervals are constructed using
the same auxiliary Monte Carlo quantiles, and all
three intervals are subjected to deterministic
refinement.

\begin{table}[htbp]
\centering
\caption{Estimated expected lengths of the
deterministically refined intervals for
$n=500$ and $f=0.10$}
\label{tab:cost_correction_example}
\begin{tabular}{lrrr}
\hline
Population
& Uncorrected spacing
& Corrected spacing
& Hedged betting\\
\hline
Binary (30\%)     & 0.0822 & 0.1738 & 0.0931\\
Binary (1\%)      & 0.0195 & 0.1174 & 0.0244\\
Symmetric beta    & 0.0413 & 0.1370 & 0.0454\\
Skewed beta       & 0.0313 & 0.1280 & 0.0343\\
Concentrated beta & 0.0141 & 0.1124 & 0.0170\\
Rare high values  & 0.0162 & 0.1144 & 0.0202\\
Constant          & 0.0074 & 0.1064 & 0.0140\\
\hline
\end{tabular}
\begin{tabnote}
\raggedright
Estimated expected lengths are rounded to four
decimal places. The largest estimated Monte Carlo
standard error among the reported estimates is
approximately $0.00012$.
\end{tabnote}
\end{table}

Across these seven population configurations,
the absolute increase in estimated expected
length induced by the correction ranges from
$0.0916$ to $0.0991$, remaining close to the
sampling fraction of $0.10$.
Its relative impact, however, varies considerably
with population variability, being particularly
pronounced for populations with small variability.
These findings are consistent with the theoretical
characterization in
Section~\ref{sec:cost_of_validity}.

Although the uncorrected spacing interval is
shorter in estimated expected length than the
hedged betting interval in all seven configurations,
the ordering is reversed after applying the
correction.
This comparison illustrates the potential
efficiency gains from sharper validity corrections,
provided that the finite-sample coverage guarantee
can be retained.

\end{document}